%% file: main_261220.tex
\documentclass[11pt]{amsart}
\input{command}

\title{Unit assignment and sign assignment for grid homology of lens space links}

\author{Yonghan Xiao}
\address{Department of Mathematics, School of Mathematical Sciences\\Peking University}
\email{judy\_xyh0530@stu.pku.edu.cn}

\makeatletter

\begin{document}
\renewcommand\arraystretch{2}

\begin{abstract}
The purpose of this paper is two-fold. Unit extension lemma is an important ingredient in the construction of a spectral sequence relating knot Floer homology and instanton knot homology from \cite{BLSY}. In first half of this paper, we generalize this lemma to lens space grid diagrams. In the second half, we provide an equivalence between combinatorially and analytically defined knot Floer homology in lens spaces over any coefficient ring. 
\end{abstract}

\maketitle
\tableofcontents

\section{Introduction}
Grid homology \cite{MOS2009knot, MOST2007grid, OSS2015grid} was introduced to provide a combinatorial description of knot Floer homology \cite{ozsvath2004holomorphicknot,Rasmussen2003} for links in $S^3$. Later, Baker, Grigsby and Hedden \cite{BGH08,BG2009grid} generalized the construction to links in lens spaces. In this paper, we mainly focus on the tilde version $\wti{GH}(Y,K;\C)$ for a knot $K$ in a lens space $Y=L(p,q)$ over complex coefficient. Here the $\C$ coefficient is based on the sign assignment studied by Celoria \cite{Celoria_2023} and Tripp \cite{tripp2021gridhomologylensspace}; see also \cite[\S 4]{MOST2007grid},\cite{Gallais2008sign}, \cite[Chapter 15]{OSS2015grid} for the sign assignment about links in $S^3$. We also consider the minus version $GH^-(Y,K;\C)$ and the hat version $\what{GH}(Y,K;\C)$ in some intermediate steps, and may omit the coefficient $\C$ for short. Note that the latter two versions are invariants of knots while the tilde version depends on the choice of a grid diagram and is an invariant of knot up to tensoring some copies of a fixed $2$-dimensional space.

The reason to consider $\wti{GH}(Y,K;\C)$ is because in \cite{TY2024infinity,BLSY}, the grid homology was used as an intermediate vector space between knot Floer homology $\what{HFK}(Y,K;\C)$ and instanton knot homology $KHI(Y,K;\C)$ to prove the dimension inequality \begin{equation}\label{eq: main inequality}
    \dim \what{HFK}(Y,K;\C)\ge \dim KHI(Y,K;\C)
\end{equation}in the case of $Y=S^3$. There, they have to use $\C$ coefficient because $KHI(Y,K;\C)$ was only defined over $\C$ \cite[\S 7]{kronheimer2010knots}. The canonical $\C$ coefficient of knot Floer homology was defined by Alishahi and Eftehkary \cite[\S 5]{AE15}. The relation to $\wti{GH}(Y,K;\C)$ for $Y=S^3$ was studied in \cite{Sarkar2011sign,Eftehkary2021sign}.

In the first half, we generalize the technical result \cite[Theorem~11.3]{BLSY} to lens space grid diagrams. The author expects that this will lead to a generalization of \cite[Theorem~11.5]{BLSY} to lens spaces, which in turn leads to a spectral sequence relating stabilized knot Floer homology and instanton knot homology in lens spaces.

\bprop\label{prop:unit extension lem}
For a lens space grid diagram of size $n\ge 3$, any $X$-free unit assignment
$$\cU : \eRect_{X=0}\ra \Ct$$
extends uniquely to a unit assignment 
$$\wti{\cU }:\eRect \ra \Ct.$$ Moreover, any two unit assignments or any two sign assignments are gauge equivalent.
\eprop

In the second half, we make a more detailed discussion on sign assignments and orientation systems on knot Floer chain complexes for lens space links and prove the following identification, as promised in \cite{YH2025grid}.

\bprop\label{prop: main identification}
For a fixed grid diagram $\bG$ of grid number $n$ for a link $L\subset Y=L(p,q)$ of $l$ components, there are isomorphisms \[\wti{GH}(\bG;\C)\cong \what{HFK}(Y,L;\C)\ot W^{\otimes (n-l)},\]\[GH^-(Y,L;\C)\cong HFK^-(Y,L;\C),\aand\what{GH}(Y,L;\C)\cong \what{HFK}(Y,L;\C).\]These isomorphisms respect spin$^c$ structures, Maslov gradings, and Alexander gradings, and actions of formal $U$-variables. The coefficients $\C$ could be replaced by $\Z$ or any other ring. 
\eprop
\brem\label{rem: gradings}
The identification of the spin$^c$ structures and the bigradings has been done in \cite{BGH08}. Since those structures are independent of the coefficient ring and the generators are canonically identified once we fix a grid diagram, we will focus on the identifications of the differentials. One may also replace the knot Floer homology by the link Floer homology defined in \cite{ozsvath2008multivariable}. The main difference is that the latter inherits a multi-Alexander grading instead of a single Alexander grading.
\erem
\brem\label{rem: id two ways}
The corresponding cases for $Y=S^3$ can be obtained \cite{Sarkar2011sign,Eftehkary2021sign}. More precisely, there are two approaches to conclude the results.
\begin{enumerate}
    \item For a knot, there is only one weak equivalence class of sign assignments in the sense of \cite[\S 3]{Sarkar2011sign}. Then \cite[Lemma 3.8 and Theorem 3.10]{Sarkar2011sign} imply the isomorphisms for the tilde and hat versions. The weakness of this approach is that it does not apply to links with more components or the minus version.
    \item Alternatively, we can apply \cite[Theorem 1.1]{Eftehkary2021sign} and \cite[Lemma 3.8]{Sarkar2011sign} and verify directly by definition that the false sign assignment and the true sign assignment in \cite[Remark 2.1]{Eftehkary2021sign} correspond to the same weak equivalent class of sign assignments. This approach works for all links but does not work for minus version. The case of minus version is resolved by the first author \cite[Theorem 5.4]{YH2025grid}, which is motivated by the current paper.
\end{enumerate}
\erem
\begin{org}
The rest of the paper is organized into three sections. We review the definition of grid homology in lens spaces in \S \ref{sec:Grid diagram and various assignments} and introduce the various notions of assignments on lens space grid diagrams, prove the unit extension lemma \ref{prop: unit extension lemma} in \S \ref{sec: Unit extension lemma-section}, and prove Proposition \ref{prop: main identification} in \S\ref{sec: Identification of grid and knot Floer homology}.
\end{org}

\begin{ack}
This work was motivated by a talk given by Fan Ye at Geometry and Topology Seminar at Peking University in December, 2024. The author thanks Zhenkun Li and Fan Ye for helpful discussion during the preparation of this paper. She is also grateful to Prof. Yi Ni, who provided reference on sign assignment to her which inspired this work. The paper was prepared during the winter of 2024-2025 without any generative AI use, but the first version of this paper was posted in a hurry due to the appearance of conflicted AI generated results \cite{hexagon:2612.04421v2}.
\end{ack}

\section{Grid diagram and various assignments}\label{sec:Grid diagram and various assignments}

\subsection{Grid homology of lens space links}\label{sub:Grid homology of lens space links}

In this subsection, we sketch the construction of grid homology for lens space links; see \cite{BGH08} for more details. Readers who are familiar with grid homology can skip this section.

The term ``grid" originates from the ``grid diagram", which is defined as follows.

We fix a pair of coprime integers $p,q\in \Z$ with $p>0$ and $|q|\in (0,p)$ for the lens space $L(p,q)$, which is defined as the $-\frac{p}{q}$ surgery on the unknot in $S^3$.

\bdefn\label{defn: Grid diagram} (\cite[Definition 2.1]{BGH08})
A \emph{(twisted toroidal) grid diagram} $\bG$ with \emph{grid number} $n$ or \emph{size} $n$ for $L(p,q)$ is a five-tuple $(T^2,\alpha,\beta,O,X)$. 
\begin{itemize}
    \item $T^2$ is the standard oriented torus. We define it as the quotient space $\R^2/\Z^2$.
    \item $\alpha=\{\alpha_1,\ldots,\alpha_n\}$ consists of the images of horizontal lines $y=\frac{i-1}{n}$ for $i=1,,\ldots,n$. The complement $T^2\backslash\alpha$ has $n$ annular connected components, which we shall call rows (horizontal annuli) of the grid diagram.
    \item $\beta=\{\beta_1,\ldots,\beta_n\}$ consists of the images of slanted lines $y=-\frac{p}{q}(x-\frac{i-1}{pn})$ for $i=1,,\ldots,n$. The complement $T^2\backslash\beta$ also has $n$ annular connected components, which we shall call columns (vertical annuli) of the grid diagram.
    \item $O=\{O_1,\ldots,O_n\}$ consists of $n$ marked points in $T^2\backslash(\al\cup\be)$ with the property that there is one $O$-mark in each column and one $O$-mark in each row.
    \item $X=\{X_1,\ldots,X_n\}$ consists of $n$ points in $T^2\backslash(\al\cup\be)$ with property that there is one $X$-mark in each column and one $X$-mark in each row. Moreover, we assume no $X$-marks and $O$-marks lie in the same connected component of $T^2\backslash(\al\cup \be)$.
\end{itemize}
\edefn
\brem
In the case of $S^3$, there is no grid diagram of size $1$ because there is only one connected component of $T^2\backslash(\al\cup \be)$. Grid diagrams of size $1$ for lens spaces correspond to simple knots studied in \cite{Rasmussen2007,Hedden2011simple}. For a fixed lens space knot, we can always assume the grid number of the corresponding grid diagram is arbitrarily large by stabilization operation in \cite[Figure 12]{BG2009grid}.
\erem
Given a grid diagram as in Definition \ref{defn: Grid diagram}, we can construct a link $L$ in $L(p,q)$ by taking the union of segments connecting $O$- and $X$-marks in each row and column, with the horizontal segments oriented from $O$ to $X$ and slanted segments oriented from $X$ to $O$. At every intersection point, the horizontal segment appears as the underpass and slanted segment appears as the overpass. See Figure \ref{fig:An example of grid diagram for a link in L(4,1)} for an example. It is known from \cite[Proposition 4.3]{BGH08} that every link in a lens space can be obtained from some grid diagram as above. From now on, we fix the ambient lens space $Y=L(p,q)$ with $p>1$, $|q|\in (0,p)$, and $\gcd(p,q)=1$. Also, we fix a grid diagram $\bG$ with grid number $n$.

\bdefn\label{defn: rectangle}
Given a pair of generators $\bfx$ and $\bfy$ in $\bfS$, we say an embedded rectangle $r$ \emph{connects} $\bfx$ to $\bfy$ in the torus $T^2$ if the following hold:
\begin{itemize}
\item $\bfx$ and $\bfy$
agree on all but two components;
\item all four corners of $r$ are intersection points in $\bfx\cup \bfy$;
\item if we traverse each horizontal boundary components of $r$ in the direction dictated by the orientation that $r$ inherits from $T^2$, then the arc is oriented so as to go from a point in $\bfx$ to a point in $\bfy$.
\end{itemize}
Such an embedded rectangle is called \emph{empty} if it contains no components of $\bfx$ or $\bfy$ in its interior. For an embedded rectangle $r$, we define its \emph{width} $w(r)$ (resp. \emph{height} $h(r)$) as the number of vertical (resp. horizontal) annuli that it crosses. An embedded rectangle is called \emph{thin} if it has width one.

Let $\Rect(\bfx,\bfy)$ denote the collection of embedded rectangles connecting $\bfx$ and $\bfy$ and let $\Rect$ denote the union of all embedded rectangles. Let \[\eRect(\bfx,\bfy)\text{ (resp. }\tRect(\bfx,\bfy)\text{)}\]be the sets of empty (resp. thin) embedded rectangles, and let $\eRect$ (resp. $\tRect$) be the union of all empty (resp. thin) embedded rectangles.

For two rectangles $r_1 \in \Rect(\bfx,\bfy)$ and $r_2 \in \Rect(\bfy,\bfz)$, we can concatenate them to obtain a positive domain from $\bfx$ to $\bfz$, which we denote by $r_1 * r_2$.
\edefn

The chain complex $\wti{GC}(\bG)$ of grid homology is generated by $n$-tuples of intersection
points $\bfx=(x_1,\dots,x_n)$ with $x_i\in \al_i\cap \be_{\sigma(i)}$ for some $\sigma$ in the symmetry group $\fS_n$ of $n$ elements. Let $\bfS=\bfS(\bG)$ denote the set of generators. Note that $|\bfS|=|\fS_n\times (\Z/p)^n|=n!\times p^n$. The differential $\partial_{\wti{GC}(\bG)}$ is obtained by counting empty embedded rectangles that are disjoint from $O$-marks and $X$-marks. We will also consider hat and minus version of the grid homology, whose chain complex and differential will be written down explicitly in Section~\ref{sub:Sign assignment and unit assignment} after we introduce various assignment on rectangles. 

An example of a grid diagram $\bG$ of a lens space link is shown in the left picture of Figure \ref{fig:An example of grid diagram for a link in L(4,1)} for an example. To make a grid diagram easier to draw, we use the approach in \cite[Definition 2.1]{Celoria_2023}as follows.

We fix a fundamental domain for $\bG$ in $\R^2$
\[0\le y< 1 ,~ -\frac{q}{p}y\le x<-\frac{q}{p}+1.\]
We draw the slanted $\beta$-curves as union of $p$ vertical segments. See the right-handside of Figure \ref{fig:An example of grid diagram for a link in L(4,1)}.

\begin{figure}
		\begin{overpic}[width=0.9\textwidth]{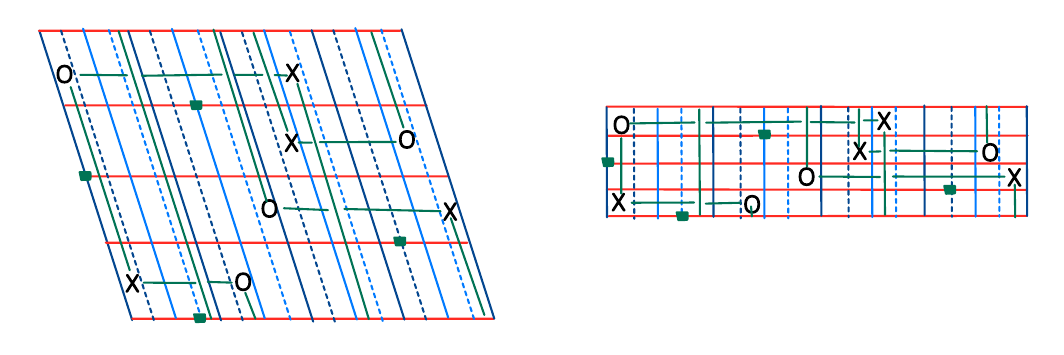}
			
		\end{overpic}
		
		\centering
		\caption{An example of grid diagram for a link in $L(4,1)$.} Both figures are grid diagrams for a two-component link in $L(4,1)$. The left one shows the diagram in its fundamental domain. We redraw it in the right picture following the convention in \cite[Definition 2.1]{Celoria_2023}. The green mark points shows a generator $\bfx=((143),0,3,0,1)$.
		\label{fig:An example of grid diagram for a link in L(4,1)}
	\end{figure}

\subsection{Sign assignment and unit assignment}\label{sub:Sign assignment and unit assignment}
Note that if we do not specify the signs of the counting of the rectangles, the construction of $\wti{GH}(\bG)$ is only valid over $\F_2$. To define it over $\Z$ or $\C$, we introduce the following definition.
\bdefn[{\cite[Definition 11.2]{BLSY}}]\label{defn: unit assignment}
A \emph{unit assignment} is a map
\[\cU:\eRect\ra \Ct\]
such that the followings hold.
\begin{itemize}
		\item [(Sq)] For any four rectangles $r_1,r_2,r_3,r_4\in \eRect$ such that
		$$r_1*r_2=r_3*r_4,$$
		we have
		$$\cU (r_1)\cU (r_2)=-\cU (r_3)\cU (r_4).$$
		\item [(Ver)] If $r_1,r_2\in \eRect$ are two rectangles such that $r_1*r_2$ is a vertical annulus, then
		$$\cU (r_1)\cU (r_2)=-1.$$
		\item [(Hor)] If $r_1,r_2\in \eRect$ are two rectangles such that $r_1*r_2$ is a horizontal annulus, then
		$$\cU (r_1)\cU (r_2)=1.$$
	\end{itemize}

A \emph{gauge transformation} is a map
$$f:\bfS(\bG)\ra\Ct.$$Two unit assignments $\cU$ and $\cU^\p$ are called \emph{gauge equivalent} if there is a gauge transformation $f$ such that for any rectangle $r\in \eRect(\bfx,\bfy)$, we have
$$f(\bfy)\cU(r)=\cU^\p(r)f(\bfx).$$

Similarly, a \emph{sign assignment} is a map
$$\mathcal{S}:\eRect\ra \{\pm1\}$$
which is also a unit assignment. The gauge equivalence is also defined similarly.
\edefn

\brem\label{rem: spin c}
 The set of generators $\bfS(\bG)$ splits into $p$ subsets according to spin$^c$ structures on $L(p,q)$. Two generators $\bfx$ and $\bfy$ belong to the same spin$^c$ structure if and only if they can be connected by a sequence of (not necessarily empty) rectangles. A priori, when consider the unit or sign assignment as in Definition \ref{defn: unit assignment}, we can fix a spin$^c$ structure $\fs$ on $L(p,q)$ and consider the set $\bfS_\fs$ of generators belonging to $\fs$ and the set $\Rect_\fs$ of embedded rectangles that connect generators in $\bfS_\fs$. We can also define $\eRect_\fs$ and $\tRect_\fs$ similarly.
\erem
\brem\label{rem: our sign assignment}
The sign assignment in Celoria \cite[Definition 3.1]{Celoria_2023} is a little different from that in Definition \ref{defn: unit assignment}, which a map\[\wti{\cS}:\Rect\to \{\pm 1 \}\]that satisfying rules (Sq), (Ver), and (Hor). By \cite[Theorem 3.7]{Celoria_2023} and the discussion after \cite[Remark 3.9]{Celoria_2023}, there exists a unique sign assignment up to gauge equivalence in Celoria's definition. Since $\eRect\subset \Rect$, we also obtain the existence of the sign assignment in our definition. Since a sign assignment is a special case of a unit assignment, we also obtain the existence of the unit assignment. We will prove the uniqueness of unit assignment or sign assignment up to gauge equivalence in Proposition \ref{prop: unit extension lemma}. Inspired by the results in \cite[\S 5.2]{OSS2014sign} about sign assignments for $S^3$, the authors expect that any sign assignment in our definition extends uniquely to that in Celoria's definition. Since we do not need this fact, we leave the complete disussion to the future.
\erem
From the existence and the uniqueness of the sign (resp. unit) assignment, we can define $\wti{GH}(\bG)$ over $\Z$ (resp. $\C$) up to isomorphism.

We will also consider the minus version of grid homology $GH^-(\bG)$. The corresponding chain complex $GC^-(\bG)$ is generated by $\bfS(\bG)$ over $\cR=\C[\{U_p\}_{p\in [1,n]}]$. The differential $\partial_{GC^-(\bG)}$ for two generators $\bfx$ and $\bfy$ is defined by\[\langle \partial_{GC^-(\bG)}\bfx,\bfy\rangle=\sum_{\substack{r\in\eRect(\bfx,\bfy)\\r\cap X=\varnothing}}\cS(r)\cdot\prod_{p=1}^nU^{|r\cap O_p|}_p,\]
where $\cS(r)$ is the sign assignment from Remark \ref{rem: our sign assignment}. By construction, we have\begin{equation}\label{eq: tensor GH}
    \partial_{\wti{GC}(\bG)}=\partial_{GC^-(\bG)}\ot_{\cR}\id_{\C},
\end{equation}where we regard $\C$ as a $\cR$-module by setting the action of $U_p$ to be zero for any $p=1,\ldots,n$.

Finally, we define the hat version of grid homology $\what{GH}(\bG)$ by taking the homology of the following chain complex\[\what{GC}(\bG)=GC^-(\bG)/(U_1=\cdots=U_l=0),\]where $U_1,\ldots, U_{l}$ correspond to $O_1,\ldots,O_{l}$ lie on each component of $L$, respectively. From \cite[Propositin 4.6.15]{OSS2015grid}, we have\begin{equation}\label{eq: wti and what}
    \wti{GH}(\bG)=\what{GH}(\bG)\otimes W^{\otimes (n-l)},
\end{equation}for $W= \C_{(0,0)}\oplus \C_{(-1,-1)}$ .

All versions of grid homology $\wti{GH}(\bG)$, $GH^-(\bG)$, and $\what{GH}(\bG)$ are triply graded by the spin$^c$ structures on $L(p,q)$, the Maslov grading $M$, and the Alexander grading $A$. Indeed, those gradings do not depend on the choice of grid diagrams.

\bdefn[{\cite[Definition 11.1]{BLSY}}]\label{defn: X free unit assignment}
We write$$\eRect_{X=0}=\{r\in \eRect\mid r\text{ avoids all }X\text{-marks}\}.$$

An \emph{$X$-free unit assignment} is a map
	$$\cU :\eRect_{X=0}\ra \Ct$$
	such that the followings hold.
	\begin{itemize}
		\item [(Sq-0)] For any four rectangles $r_1,r_2,r_3,r_4\in \eRect_{X=0}$ such that
		$$r_1*r_2=r_3*r_4,$$
		we have
		$$\cU (r_1)\cU (r_2)=-\cU (r_3)\cU (r_4).$$
		\item [(Cross)] Let $r\in \eRect$ be a $1\times 1$ square that contains an $X$-mark. If $r_1,r_2\in \eRect_{X=0}$ are two rectangles such that $r_1*r$ is a vertical annulus, and $r_2*r$ is a horizontal annulus, then
		$$\cU (r_1)=-\cU (r_2).$$
	\end{itemize}
\edefn

Now we can restate our main proposition. 

\bprop[Unit extension Lemma]\label{prop: unit extension lemma}
For a lens space grid diagram of size $n\ge 3$, any $X$-free unit assignment, any $X$-free unit assignment
$$\cU : \eRect_{X=0}\ra \Ct$$
extends uniquely to a unit assignment 
$$\wti{\cU }:\eRect \ra \Ct.$$ Moreover, any two unit assignments or any two sign assignments are gauge equivalent.
\eprop

\subsection{Extra cases in differentials}\label{Special cases appearing partial^2}
To prove the unit extension lemma, it is important to understand how $\partial^2=0$ is proved.

The argument of $\partial^2=0$ in grid chain complex is a little bit harder for lens space links than links in $S^3$. To show $\partial^2=0$, we need to consider the cases when two generators $\bfx$ and $\bfz$ can be connected by a sequence of two rectangles. 

\begin{figure}
		\begin{overpic}[width=0.9\textwidth]{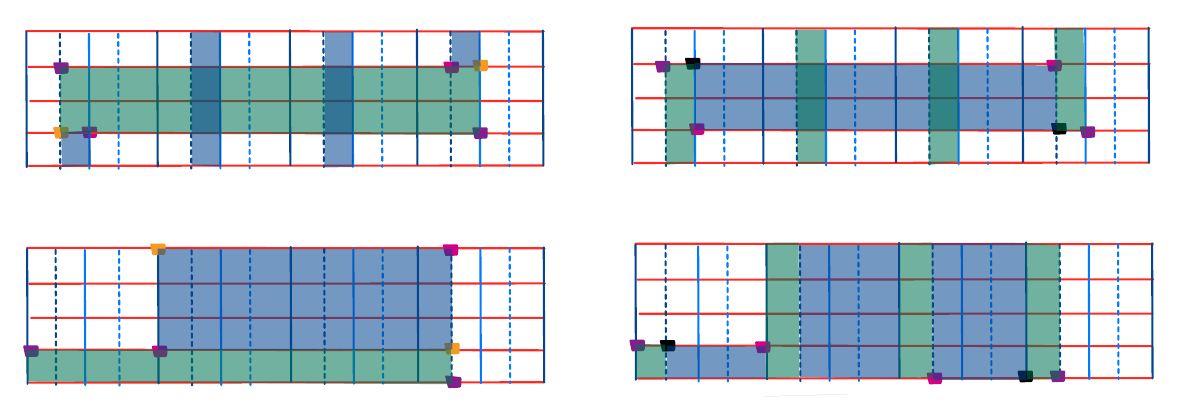}
			
		\end{overpic}
		
		\centering
		\caption{Special phenomenon in lens spaces, using $L(4,1)$ as example. We show two possible ways when $\bfz$ appears in $\partial^2 \bfx$ and $\bfx$ differs from $\bfz$ by two components. In each row, we show $\bfx$ in pink, intermediate points $\bfy$ and $\bfy^\p$ in orange and black, respectively, and $\bfz$ in purple. We have $r_1^\p\ast r_2^\p=r_1\ast r_2$, for $r_1$, $r_1^\p$ (resp. $r_2$, $r_2^\p$) colored in blue (resp. green) in left and right pictures, respectively.}
		\label{fig:Special phonomenon in lens spaces}
	\end{figure}

In the $S^3$ case, the number $| \bfx \backslash (\bfx\cap \bfz)|$ can only equal to $0$, $3$, or $4$. However, in the lens space case, the generators $\bfx$ and $\bfz$ can differ by exactly two components. In Figure \ref{fig:Special phonomenon in lens spaces}, we list the examples of ``exotic'' phenomenon that may happen in the lens space case for the juxtapositions of rectangles, as noted in \cite[Proposition 2.11]{Celoria_2023}, see also \cite[Proposition 3.6]{tripp2021gridhomologylensspace}.

There are two possible cases when $| \bfx \backslash (\bfx\cap \bfz)|=2$:\begin{enumerate}
    \item The rectangle starting from $\bfx$ does not intersect all $\alpha$ curves. In this case, we choose an appropriate fundamental domain so that both rectangles do not go across the top and bottom boundaries of the planar diagram. See lower left diagram in Figure \ref{fig:Special phonomenon in lens spaces};
    \item The rectangle starting from $\bfx$ hits each $\alpha_i$ at least once. See the other three diagrams in Figure \ref{fig:Special phonomenon in lens spaces}.
\end{enumerate}

This is the classification criterion given in \cite[Proposition 2.11]{Celoria_2023}. Alternatively, after knowing the existence of an alternative decomposition, we can classify the cases of $| \bfx \backslash (\bfx\cap \bfz)|=2$ as \begin{enumerate}
    \item The rectangles $r_1$ and $r_2^\p$ have different widths and both $r_1$ and $r_2$ have widths larger than $n$. This corresponds to the first row in Figure \ref{fig:Special phonomenon in lens spaces};
    \item The rectangles $r_1$ and $r_2^\p$ share same width. This corresponds to the second row in Figure \ref{fig:Special phonomenon in lens spaces}.
\end{enumerate}

The second way of classification will be useful when we prove Proposition \ref{prop: unit extension lemma} in \S \ref{sec: Unit extension lemma-section}.

\section{Unit extension lemma}\label{sec: Unit extension lemma-section}
The main purpose of this section is to generalize the results from \cite[\S 11]{BLSY} to grid diagrams of lens space links. Our procedure in establishing the theorem is almost identical to theirs, but many technical details need to be modified due to the special phenomenon we listed in \S \ref{Special cases appearing partial^2}. Throughout this section, we consider a grid diagram $\bG$ of grid number $n$ for a link in $L(p,q)$.

\subsection{Summary}\label{subsec: summary}

In this subsection, we provide an outline of the proof of Proposition \ref{prop: unit extension lemma}. We almost follow the proof in \cite[\S 11]{BLSY}, so we will only demonstrate the novel parts for lens space links and omit details otherwise.

From Remark \ref{rem: spin c}, we can fix a spin$^c$ structure $\fs$ on $L(p,q)$ and only consider generators and rectangles corresponding to $\fs$.
The final result is obtained by applying the procedure to each spin$^c$ structure. For simplicity, the notations \[\bfS_\fs,~\Rect_\fs,~\eRect_\fs,~\tRect_\fs,\aand \eRect_{X=0,\fs}\]are all about one fixed spin$^c$ structure.

{\bf Step I.}
We define $\wtU$ on all thin rectangles. Since each column contains exactly one $X$-mark, a thin rectangle contains at most one $X$-mark. If $r$ does not contain any $X$-mark, then $r\in \eRect_{X=0,\fs}$, we can just let 
\[\wtU(r)=\cU(r).\]
If $r$ contains an $X$-mark, then we consider the vertical complement $\what{r}$ of $r$. That is, we have a unique thin rectangle $\what{r}$ such that $r\ast \what{r}$ is a vertical annulus. Since they share the same column, $\what{r}$ can not contain any $X$-mark, so we can define \[\wtU(r)=-\cU(\what{r})^{-1}.\]

{\bf Step II.} We prove that $\wtU$ constructed in Step I satisfies three rules (Sq-thin), (Hex-thin), and (Ver) in the definition of a vertical sign assignment as in \cite[Definition 4.9]{MOST2007grid}. We list their rules for readers' convenience.

\begin{itemize}
    \item[(Sq-thin)] Given any thin rectangle $r_1\in \tRect_\fs(\bfx,\bfy)$ and $r_1\in \tRect_\fs(\bfy,\bfz)$ with distinct corners, if $r^\p_1\in \tRect_\fs(\bfx,\bfy^\p)$ and $r^\p_2\in \tRect_\fs(\bfy^\p,\bfz)$ are two other rectangles such that $r_1\ast r_2=r_1^\p\ast r_2^\p$, then we have \[\wtU(r_1)\wtU(r_2)=-\wtU(r^\p_1)\wtU(r^\p_2).\]
    \item[(Hex-thin)] Given any thin rectangle $r_i\in \tRect_\fs(\bfx_i,\bfx_{i+1})$ and $r_i^\p\in \tRect_\fs(\bfx^\p_{i},\bfx^\p_{i+1})$ for $i=1,2,3$ with $\bfx_1=\bfx^\p_1$ and $\bfx_4=\bfx^\p_4$ such that the union of the support of $r_1$ ,$r_2$ and $r_3$ is a nonempty rectangle (with width two) we have that  
\[\wtU(r_1)\wtU(r_2)\wtU(r_3)=\wtU(r^\p_1)\wtU(r^\p_2)\wtU(r^\p_3).\]
\item [(Ver)] If $r_1,r_2\in \eRect_\fs$ are two rectangles such that $r_1*r_2$ is a vertical annulus, then
		$$\wtU (r_1)\wtU (r_2)=-1.$$
\end{itemize}

This follows from \cite[\S 11.3]{BLSY} directly since the special phenomenon of lens space grid diagrams that we list in \S \ref{Special cases appearing partial^2} never happens if we restrict ourselves to thin rectangles. We omit the details of this step.

{\bf Step III.}
We define $\wtU$ for all empty rectangles so that it satisfies rules (Sq) and (Ver). We do almost the same as in Step III in \cite{BLSY}, but there is a new case to deal with. The extension is done by an induction on width $w$ of the rectangle. The base case $w=1$ has been done in Step I. Now suppose that $\wtU$ has been defined on all rectangles with width less than $w$ for some $w>1$. 

If $w\ne mn+1$ for some $m\in\N$, then given any $r\in \eRect_\fs(\bfx,\bfy)$ with width $w$, there is a unique rectangle $r_1$ ending at $\bfx$ with width $1$ whose upper left corner is the lower left corner of $r$. Then $r_1\ast r$ has an alternative decomposition as $r_2\ast r_3$, where $r_2$ has width $w-1$ and $r_3$ has width $1$. We define \[\wtU(r)=-\wtU(r_1)^{-1}\wtU(r_2)\wtU(r_3).\]

When $w= mn+1$ for some $m\in\N$, then for any $r\in \eRect_\fs(\bfx,\bfy)$ with such width, there is a unique rectangle $r_1$ ending at $\bfx$ with width $1$ whose upper left corner is the lower left corner of $r$ and lower right corner is the upper left corner of $r$. Then $r_1\ast r$ has an alternative decomposition as $r_2\ast r_3$, where $r_2$ has width $w-2$ and $r_3$ has width one. We define \[\wtU(r)=-\wtU(r_1)^{-1}\wtU(r_2)\wtU(r_3).\] 

One can see first row of Figure \ref{fig:Special case for lens spaces:when w(r_1)=w(r_2 p)=1} for an illustration. In this picture, the rectangles $r$ and $r_3$ are the green rectangles in the left-hand and right-hand side pictures, respectively, while $r_1$ and $r_2$ are the blue rectangles in the left-hand and right-hand side pictures, respectively.

{\bf Step IV.} For any $r\in\eRect_{X=0,\fs}$ that is not thin, we verify
\[\wtU(r)=\cU(r).\] This step is necessary to ensure that $\wtU$ is really an extension of $\cU$.

{\bf Step V.} We verify the (Hor) rule for $\wtU(r)$. We will generalize of \cite[Lemma 4.16]{MOST2007grid} to grid diagrams for lens space links, and use the (Cross) rule to verify the (Hor) rule.

{\bf Step VI.} To show the uniqueness of unit assignment up to gauge equivalence, we want to relate any two given unit assignments. To do this, we need to modify the Cayley graph construction in \cite{MOST2007grid} and \cite{BLSY} as follows. The uniqueness of the sign assignment up to gauge equivalence can be proven similarly.
\begin{enumerate}
    \item We consider thin rectangles as the symmetry group $\fS_n$ acting on the set of generators \begin{equation}\label{eq: bfS spinc}
        \bfS_\fs\cong \fS_n\times (\Z/p)^{n-1}.
    \end{equation}Recall that now $\bfS_\fs$ denote the set of generators corresponding to a fixed spin$^c$ structure so the second factor in \eqref{eq: bfS spinc} has power $n-1$ instead of $n$. Then we define the notion of unit assignment on the Cayley graph of this group action and show that the unit assignment $\wtU$ gives rise to one on the Cayley graph.
    \item We use the idea of \cite[Lemma 4.7]{MOST2007grid} and \cite[Lemma 11.18]{BLSY} to construct a gauge transformation \[f:\bfS_\fs\to \Ct.\]
    \item Finally, we use idea from \cite[Lemma 4.7]{MOST2007grid} to verify that the gauge transformation $f$ relates $\cU$ and $\wtU$.
\end{enumerate}

In the following subsections, we will prove Proposition \ref{prop: unit extension lemma} step by step. We will only focus on the extra cases for lens spaces and indicate precise references for the usual cases at the beginning of the lemmas and propositions.

For a better illustration, we will draw several diagrams to help the readers understanding our proof. All these diagrams have background manifold $L(3,1)$ unless otherwise stated. General cases are similar but involve different number of partitions in the diagrams.

\subsection{Step III and IV: extension and square rule}\label{Step III and IV: extension and square rule}
\blem[{\cite[Lemma 4.12]{MOST2007grid}, \cite[Lemma 11.9]{BLSY}}]\label{Square rule thin case}
Suppose that we have four rectangles $r_1,r_2,r_1^\p,r_2^\p\in \eRect_\fs$ with $r_1\ast r_2=r_1^\p\ast r_2^\p$, where $r_1$ and $r^\p_2$ have width one and $r_1$ and $r_2$ share one or two corners. Then we have $\wtU(r)$ for  $r=r_1,r_2,r_1^\p,r_2^\p$ satisfying (Sq) rule.
\elem 
\bpf
Besides the four cases listed in \cite[Lemma 11.9, Figure 29]{BLSY}, we need to consider the following extra cases for lens spaces.
	\begin{figure}
		\begin{overpic}[width=0.7\textwidth]{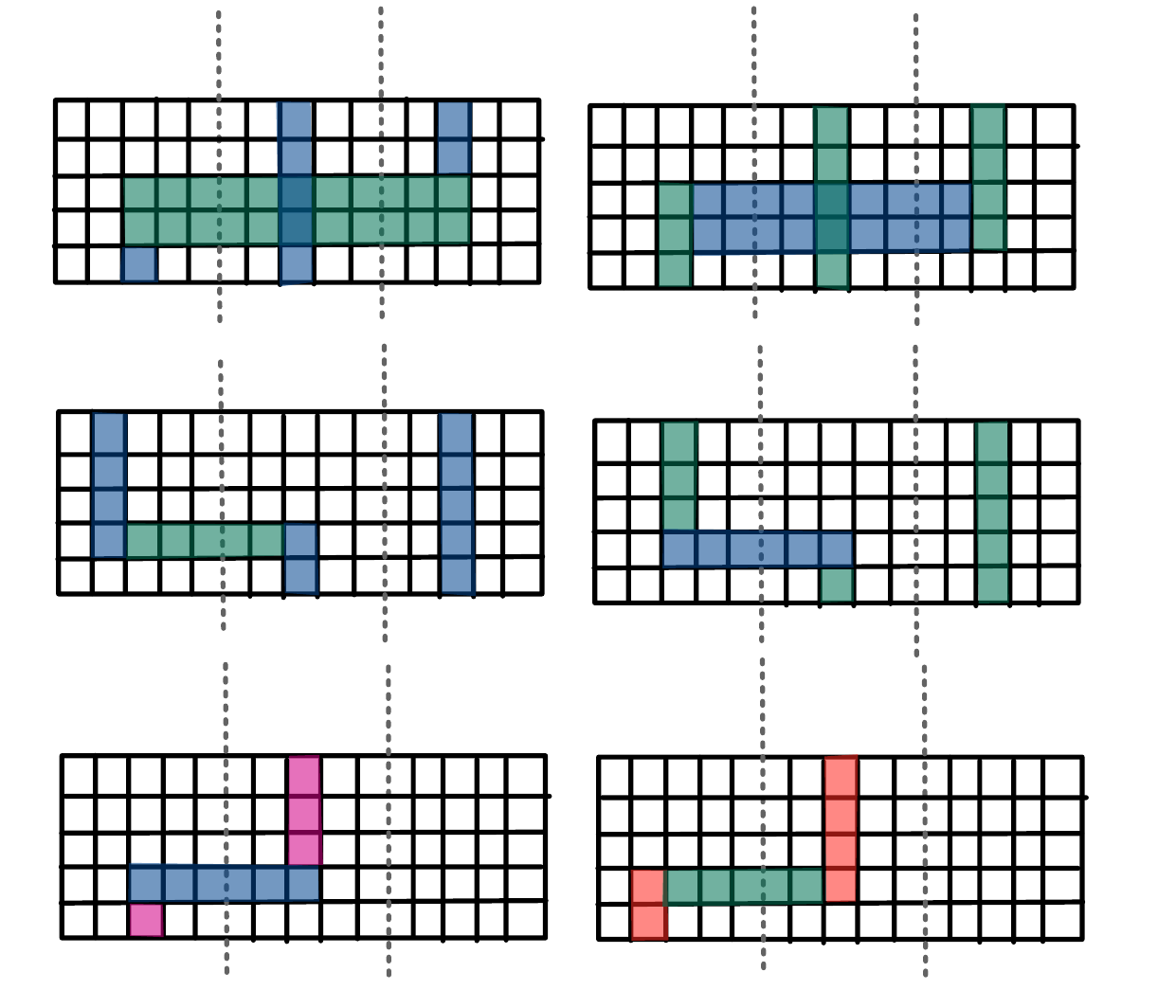}
			
		\end{overpic}
		
		\centering
		\caption{Special case for lens spaces: when $w(r_1)=w(r_2^\p)=1$.}
		\label{fig:Special case for lens spaces:when w(r_1)=w(r_2 p)=1}
	\end{figure}

    In first and second rows of Figure \ref{fig:Special case for lens spaces:when w(r_1)=w(r_2 p)=1} indicate two cases to take care of. In each row, $r_1$ and $r_2$ are shown in blue and green in the left-hand-side diagram, while $r_1^\p$ and $r_2^\p$ are shown in blue and green in the right-hand-side diagram. 
    
    For the first row, the (Sq) rule follows from definition of $\wtU$. For the case in the second row, we consider the pink rectangle $r_P$ and red rectangle $r_R$ shown in the third row. From the definition of $\wtU$, we have\[\wtU(r_1^\p)\wtU(r_P)=-\wtU(r_2)\wtU(r_R).\]
    On the other hand, we know that $r_P\ast r_1$ and $r_R\ast r_2^\p$ are vertical annuli, so \[\wtU(r_1)\wtU(r_P)=-\wtU(r_2^\p)\wtU(r_R)=-1.\]
    Multiplying the two identities together, we see that \[\wtU(r_1)\wtU(r_2)=-\wtU(r_1^\p)\wtU(r_2^\p),\] which is just the (Sq) rule for these pairs.
\epf 

\bprop[{\cite[Lemma 4.13 and Proposition 4.14]{MOST2007grid}, \cite[Proposition 11.10]{BLSY}}]\label{Square rule general case}

Suppose that we have four rectangles $r_1,r_2,r_1^\p,r_2^\p\in \eRect_\fs$ with $r_1\ast r_2=r_1^\p\ast r_2^\p$. Then we have $\wtU(r)$ for  $r=r_1,r_2,r_1^\p,r_2^\p$ satisfying the (Sq) rule.
\eprop 
\bpf
Besides the cases that have been proved in detail in \cite[Lemma 4.13 and Proposition 4.14]{MOST2007grid}, we need to take care of some special cases mentioned in \S \ref{Special cases appearing partial^2}. From \S \ref{Special cases appearing partial^2}, we have subcases distinguished by the following properties:\begin{enumerate}
    \item\label{case 1} The rectangles $r_1$ and $r^\p_2$ share the same width;
    \item\label{case 2} The rectangles $r_1$ and $r^\p_2$ have distinct widths and both of $r_1$ and $r_2$ have widths larger than $n$.
\end{enumerate}
In either case, we do induction on the width and using a cube argument as in \cite[Lemma 4.12]{MOST2007grid} and \cite[Lemma 11.9]{BLSY}. 

For Case \eqref{case 1}, the base case is that $r_1$ and $r_2^\p$ are both of width one, which has been shown in Lemma \ref{Square rule thin case}. 

\begin{figure}
		\begin{overpic}[width=0.7\textwidth]{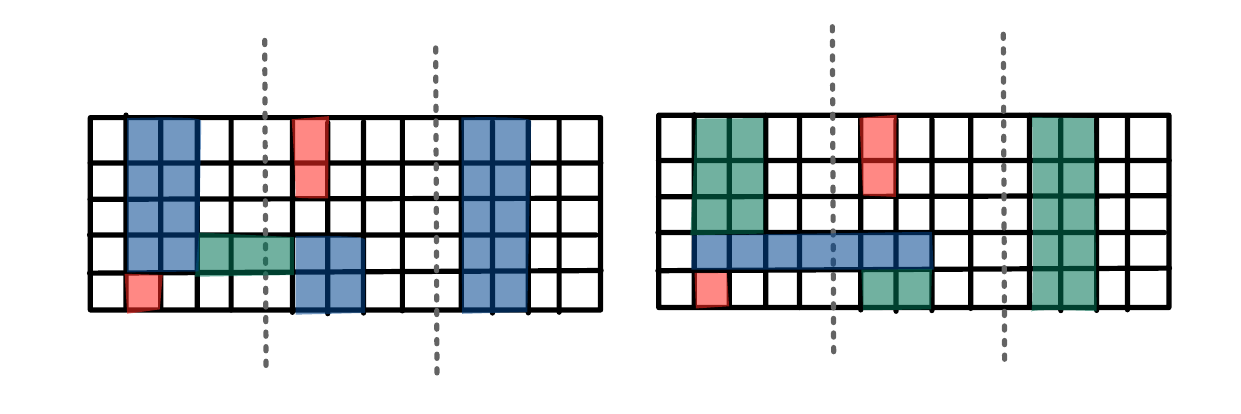}
			
		\end{overpic}
		
		\centering
		\caption{Rectangles concerned in Case \eqref{case 1}.}
		\label{fig:Rectangles concerned in case (1)}
	\end{figure}

For the inductive step, we assume that the conclusion is true when $r_1$ and $r_2^\p$ share width less than $w$, for some $w>1$. Now consider such four rectangles with $w(r_1)=w(r_2^\p)=w$, we can find a unique thin rectangle $r_0$ such that the left upper corner of $r_0$ is the lower left corner of $r_1$ and the terminal state of $r_0$ is the initial state of $r_1$. See Figure \ref{fig:Rectangles concerned in case (1)}, in which $r_0$, $r_1$, 
 and $r_2$ are colored in red, blue and green, respectively.

\begin{figure}
		\begin{overpic}[width=1.0\textwidth]{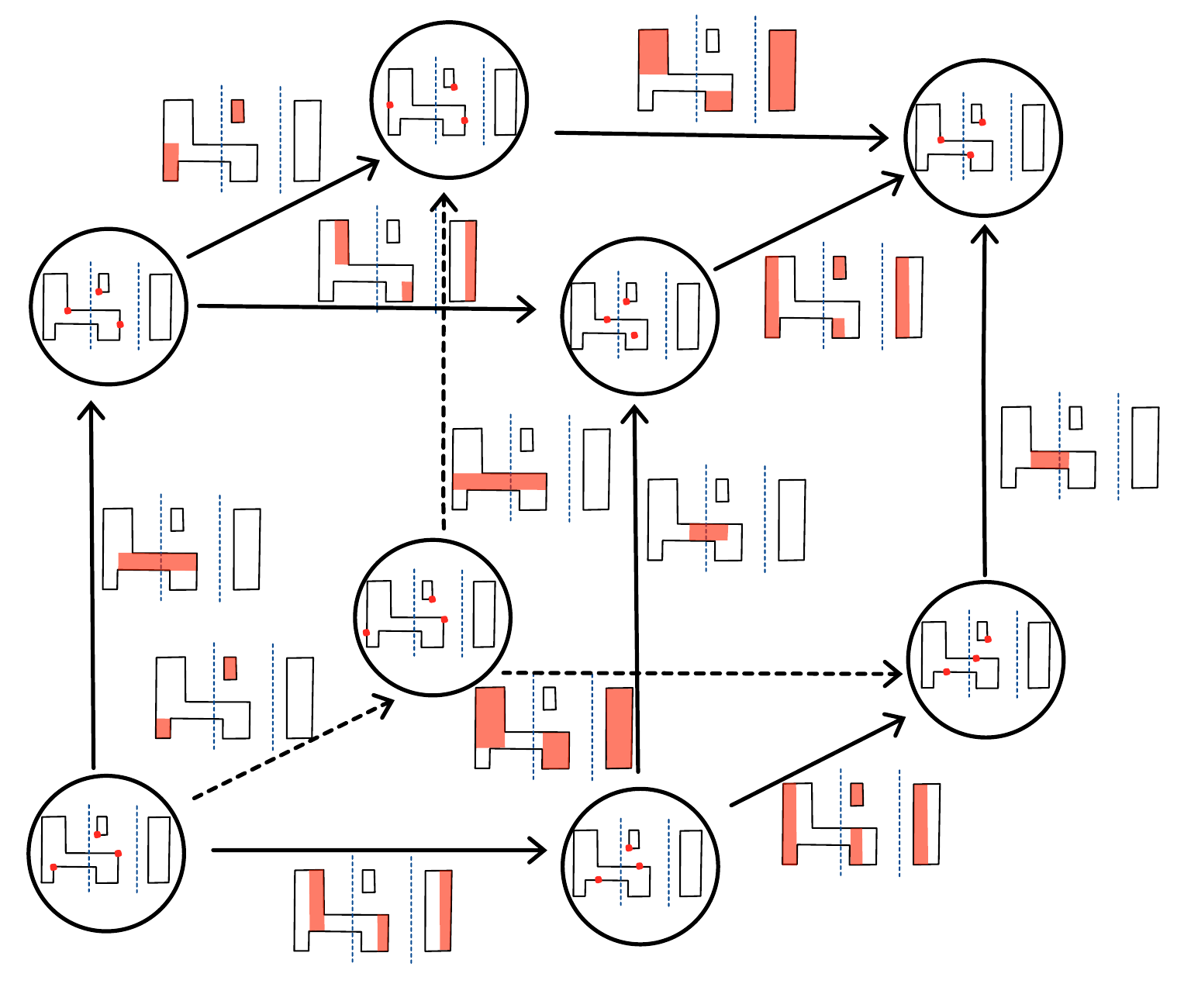}
			
		\end{overpic}
		
		\centering
		\caption{Cube for Case \eqref{case 1}.}
		\label{fig:Cube for case (1)}
	\end{figure}

Now we consider all possible decompositions of the domain $r_0\ast r_1\ast r_2$, which are listed in the cube in Figure \ref{fig:Cube for case (1)}. The square rule  that we are aiming for is equivalent to the anti-commutativity of the back face. We will show this by verifying that all other five faces anti-commute.

The anti-commutativity of the left, right, upper and lower faces follow from Lemma \ref{Square rule thin case}, while the anti-commutativity of the front face is guaranteed by the induction hypothesis. Thus, we can conclude the proof for Case \eqref{case 1}.

\begin{figure}
		\begin{overpic}[width=0.7\textwidth]{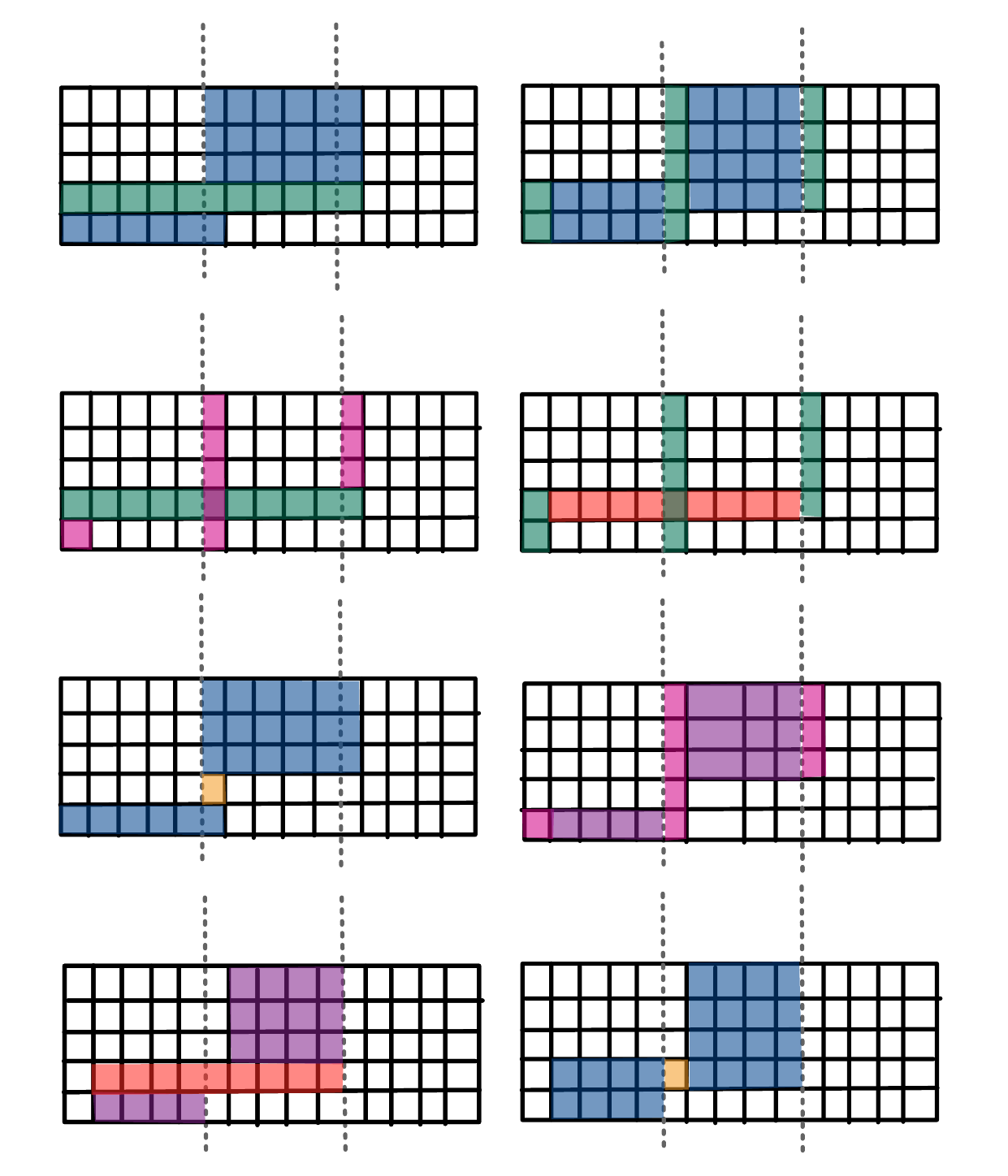}
			
		\end{overpic}
		
		\centering
		\caption{Base case for Case \eqref{case 2}.}
		\label{fig:Base case for (2)}
	\end{figure}

The proof of Case \eqref{case 2} is more subtle. This time, we do induction on the width of $r_2^\p$. We do the base case first. By observing the diagram, one can see that when $w(r_2^\p)=1$, the rectangles $r_1$ and $r_2$ are of width $m_1n+1$ and $m_2n+1$ for some $m_1,m_2\in \N$, respectively. Going back to the inductive definition of $\wtU$, we have a thin rectangle $r_P$ which is colored in pink in Figure \ref{fig:Base case for (2)}, so that $\wtU(r_2)$ is characterized by \[\wtU(r_2)\wtU(r_P)=-\wtU(r^\p_2)\wtU(r_R),\]in which $r_R$ is the rectangle that is colored in red in Figure \ref{fig:Base case for (2)}. 

On the other hand, we also have \[\wtU(r_O)\wtU(r_1)=-\wtU(r_P)\wtU(r_E),\]where $r_O$ and $r_E$ are the rectangles that are colored in orange and purple in Figure \ref{fig:Base case for (2)}, respectively.

Using the result of Case \eqref{case 1}, we also have that \[\wtU(r_E)\wtU(r_R)=-\wtU(r_O)\wtU(r_1^\p).\]

Multiplying the three identities together, we obtain \[\wtU(r_1)\wtU(r_2)=-\wtU(r^\p_1)\wtU(r^\p_2).\] Thus, we finish the proof of the base case for Case \eqref{case 2}.

\begin{figure}
		\begin{overpic}[width=0.7\textwidth]{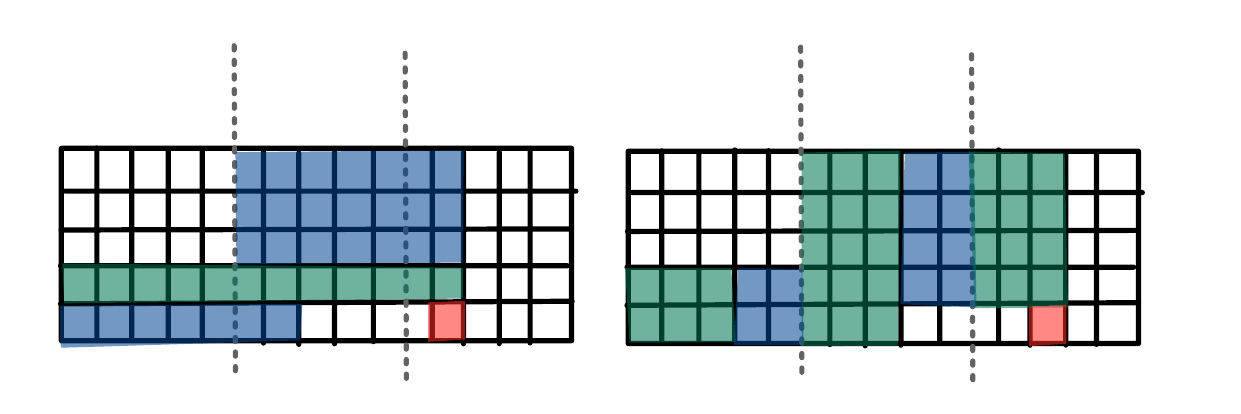}
			
		\end{overpic}
		
		\centering
		\caption{Rectangles concerned in Case \eqref{case 2}.}
		\label{fig:Rectangles concerned in case (2)}
	\end{figure}

\begin{figure}
		\begin{overpic}[width=1.0\textwidth]{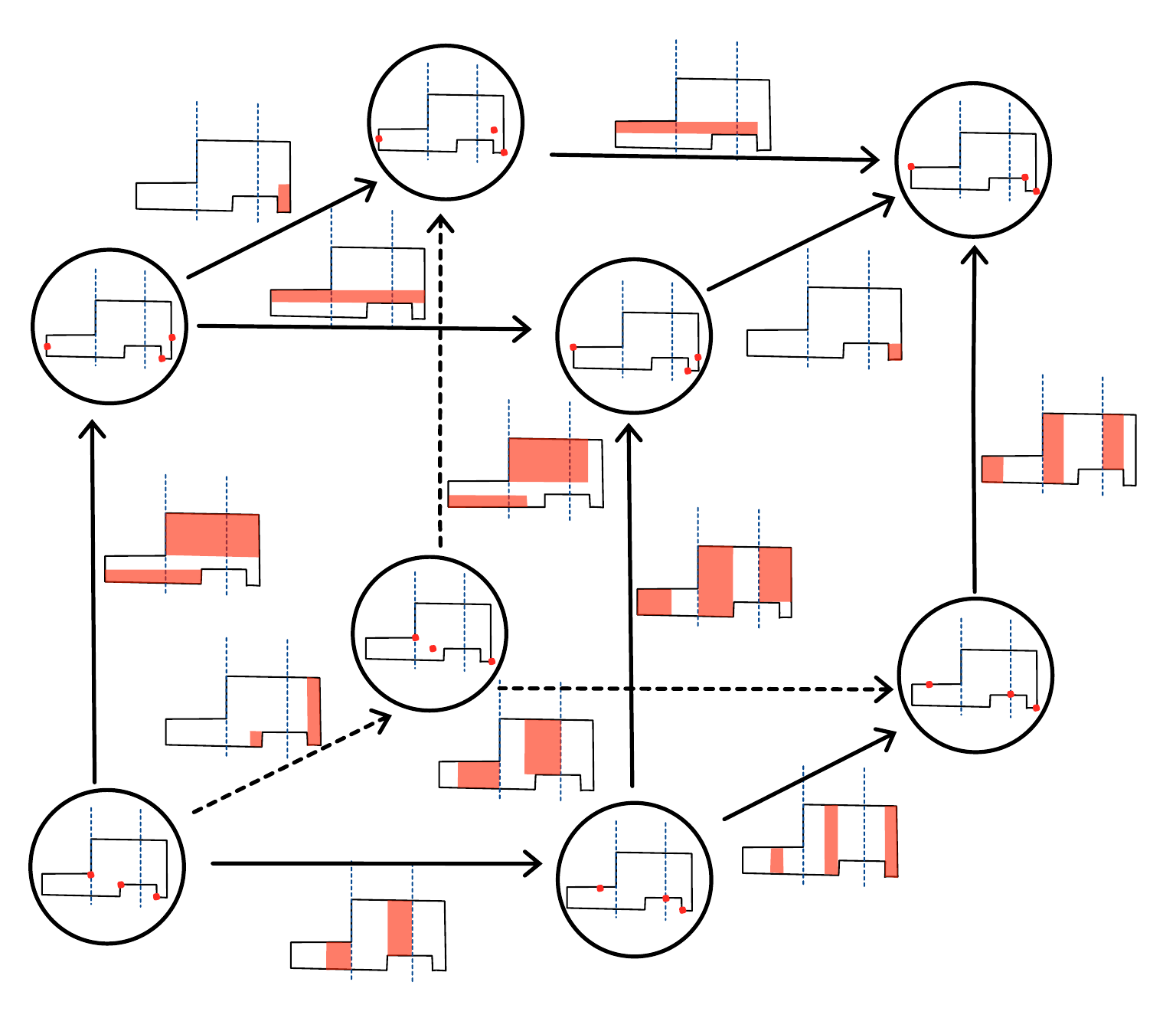}
			
		\end{overpic}
		
		\centering
		\caption{Cube for Case \eqref{case 2}.}
		\label{fig:Cube for case (2)}
	\end{figure}

For the inductive step, assume that the conclusion is true when $r^\p_2$ has width less than $w$ for some $w>1$. In this case, we can find a unique thin rectangle $r_3$ such that the upper right corner of $r_3$ is the lower right corner of $r_2$ and the terminal state of $r_2$ is the initial state of $r_3$. See Figure \ref{fig:Rectangles concerned in case (2)}, in which $r_1$, $r_2$ and $r_3$ are colored in blue, green and red, respectively. Now we consider all possible decompositions of the domain $r_1\ast r_2\ast r_3$, which are listed in the cube in Figure \ref{fig:Cube for case (2)}. The square rule that we are aiming for is equivalent to the anti-commutativity of the front face. Again, We show this by verifying that all other five faces anti-commute.

The anti-commutativity of the left, right, upper and lower faces follow from Lemma \ref{Square rule thin case}, while the anti-commutativity of the back face is guaranteed by the induction hypothesis. Thus, we conclude the proof for Case \eqref{case 2}.
\epf

\subsection{Step IV and V: horizontal rule}
\bprop[{\cite[Lemma 11.11]{BLSY}}]
Let $\cU$ be an $X$-free unit assignment and let $\wtU: \eRect_\fs\to \Ct$ be the function we constructed in Step I and II in \S \ref{subsec: summary}. Then $\wtU$ is indeed an extension of $\cU$, i.e.\ for any $r\in \eRect_{X=0,\fs}$, we have\[\cU(r)=\wtU(r).\] 
\eprop
\bpf
This is shown by an induction on width $w$ of $r$. For the base case $w=1$, the conclusion follows from the definition of $\wtU$. 

For the inductive step, consider a rectangle $r$ of width $w>1$. Then we can find rectangles $r_1$, $r_2$ and $r_3$ so that \begin{itemize}
    \item $r_1$ is of width one;
    \item $r_2$, $r_3$ have widths less than $w$;
    \item $r_1\ast r=r_2\ast r_3$.
\end{itemize}

\begin{figure}
		\begin{overpic}[width=0.7\textwidth]{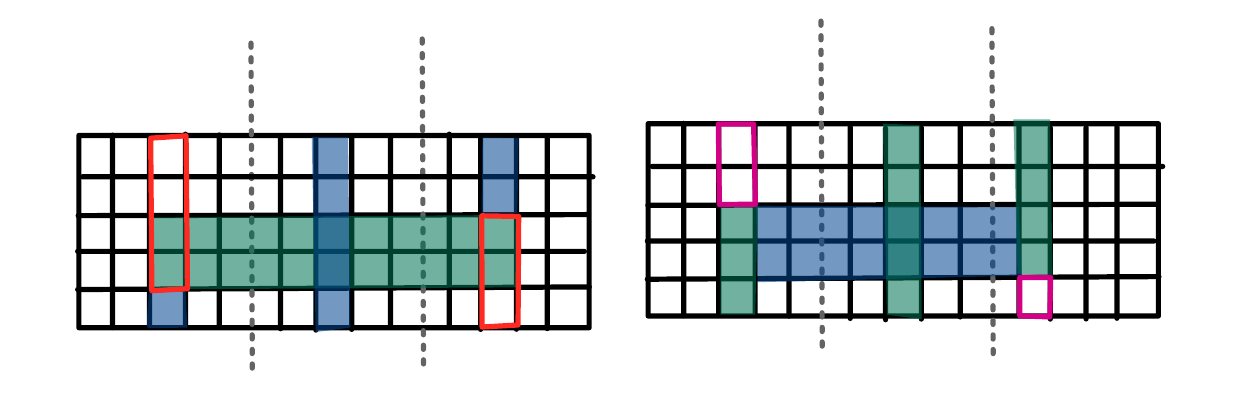}
			
		\end{overpic}
		
		\centering
		\caption{We verify $\cU$ and $\wtU$ coincide on $X$-free rectangles. In the left picture, we show $r_1$ and $r$ in blue and green, respectively. The boundary of the vertical complement $\what{r_1}$ is marked in red. In the right picture, we show $r_2$ and $r_3$ in blue and green, respectively. The boundary of the vertical complement $\what{r_3}$ is marked in pink.}
		\label{fig:Verifying cU and wtU coincide on X-free rectangles}
	\end{figure}

If the lower right corner of $r_1$ is not the upper right corner of $r$, then the conclusion follows from \cite[Lemma 11.11]{BLSY}. Otherwise, we encounter the situation shown in Figure \ref{fig:Verifying cU and wtU coincide on X-free rectangles}. As in their proof, we finish the inductive step by a discussion on the position of $X$-marks. If both $r_1$ and $r$ are $X$-free, then $r_2$ and $r_3$ are also $X$-free. Now $\cU(r)=\wtU(r)$ follows from the (Sq) rule of $\cU$ and $\wtU$ and the induction hypothesis.

Next, we take care of the case that $r_1$ contains an $X$-mark. Note that since $r_1$ is thin, it can only contain one $X$-mark. In this case, the rectangle $r_3$ also contains an $X$-mark. Taking vertical complement, we see that $\what{r_1}$ and $\what{r_3}$ do not contain any $X$-mark. Applying the square rule to $r\ast \what{r_3}= \what{r_1} \ast r_2$ and using the induction hypothesis finish the proof.
\epf

\blem[{\cite[Lemma 4.16]{MOST2007grid},\cite[Lemma 11.12]{BLSY}}]\label{Horizontal value independent of generator}
Suppose that $\wtU:\eRect_\fs\to\Ct$ satisfies the (Sq) rule. Then for any two rectangles $r_1$ and $r_2$ with height one so that $r_1\ast r_2$ is a horizontal annulus, the product $\wtU(r_1)\wtU(r_2)$ depends only on the position of the annulus, i.e.\ it is independent of the $\bfx$ for which we regard $r_1\ast r_2$ as an element in $\pi_2(\bfx,\bfx)$. 
\elem
\bpf
The proof of \cite[Lemma 4.16]{MOST2007grid} relies only on the (Sq) rule and the fact that if $\bfx$ and $\bfx^\p$ are generators sharing same components on $i$-th and $(i+1)$-th row, then they can be connected by a sequence of rectangles without corners on the $i$-th row. Since we are here considering generators in the same spin$^c$ class and rectangles between them, this fact still holds. Thus, the proof of \cite[Lemma 4.16]{MOST2007grid} works in our case verbatim.
\epf
\bcor[{\cite[Corollary 11.13]{BLSY}}]\label{Horizontal rule}
Let $\cU$ be an $X$-free unit assignment and $\wtU$ be its extension defined in Step I and II of \S \ref{subsec: summary}. Then $\wtU$ satisfies the (Hor) rule.
\ecor
\bpf
By construction, $\wtU$ satisfies the (Ver) rule. By Proposition \ref{Square rule general case}, we know that $\wtU$ satisfies the (Sq) rule. Now the (Hor) rule follows from the (Cross) rule and Lemma \ref{Horizontal value independent of generator} as shown in \cite[Corollary 11.13]{BLSY}.
\epf

Up to now, we have finished the proof of existence part of Proposition \ref{prop: unit extension lemma}.

\subsection{Step VI: uniqueness}
In this subsection, we focus on the uniqueness part of Proposition \ref{prop: unit extension lemma}. We follow the idea of \cite[\S 11.6]{BLSY}, but with necessary modifications. This is because our set of generators is no longer in correspondence with the symmetry group $\fS_n$ even after restricting to a single spin$^c$ structure.

Let $\tau_i$ be the adjacent transposition $(i,i+1)$.  Recall that in \S \ref{sub:Grid homology of lens space links}, we parametrize the set of all generators by $\fS_n\times (\Z/p)^n$. Using this coordinate, 
 we know that \begin{equation}\label{eq: notion generator}
     \bfx=(\tau,a_1,\ldots, a_n)\aand\bfy=(\sigma,b_1,\ldots,b_n)
 \end{equation}belong to the same spin$^c$ structure if and only if \[\sum_{i=1}^n a_i \equiv \sum_{i=1}^n b_i\pmod p.\]

\blem\label{Grading change of thin rectangle}
If $\bfx,\bfy \in \bfS_\fs$ can be connected by a thin rectangle $r\in \tRect_\fs(\bfx,\bfy)$ which lies between the $i$-th and $(i+1)$-th $\beta$ curves, then the difference of the Maslov gradings satisfy \[M(\bfx)-M(\bfy)=\pm1.\]
\elem
\bpf
This follows directly from the following formula \[M(\bfx,\bfy)=1-2\sum_{i=1}^{n} n_{O_i}(r)\]from \cite[Proposition 2.11]{Celoria_2023} and \cite[Proposition 4.4]{tripp2021gridhomologylensspace}.
\epf

Note that if $\bfx,\bfy \in \bfS_\fs$ can be connected by a thin rectangle \[r\in \eRect_\fs(\bfx,\bfy)\text{ or } \eRect_\fs(\bfy,\bfx)\]that lies between the $i$-th and $(i+1)$-th $\beta$ curves, in the notion of \eqref{eq: notion generator}, we must have 
\[\tau=\sigma\circ \tau_i,~b_i=a_i+k,\]\[ \aand b_{i+1}=a_{i+1}-k\text{ for }k=a_{i+1}-a_{i}.\]

We will make use of the following directed graph $\bfG_\fs$ which replaces the Cayley graph in the existing argument. The vertex set of $\bfG_\fs$ is $\bfS_\fs$, that is, all those generators belonging to the fixed spin$^c$ structure $\fs$. There is an edge labeled by $\tau_i$ from $\bfx$ to $\bfy$ if there exists a thin rectangle in $\eRect_\fs(\bfx,\bfy)$ as described above and $M(\bfx)=M(\bfy)-1$. One may notice that for a fixed generator $\bfx=(\tau,a_1,\ldots, a_n)$, there may be more than one generator of the form $\bfy=(\tau\circ\tau_i,b_1,\ldots,b_n)$ which admits an empty rectangle in $\eRect_\fs(\bfx,\bfy)$ or $\eRect_\fs(\bfy,\bfx)$. 

However, from previous paragraph, one can see that there is exactly one generator $\bfy$ with a thin rectangle in $\eRect_\fs(\bfx,\bfy)$ (or $\eRect_\fs(\bfy,\bfx)$) and $M(\bfx)=M(\bfy)-1$ (or $M(\bfx)=M(\bfy)+1$). Thus, for each vertex $\bfx$ and any $i$, there is exactly one edge labeled $\tau_i$ with an end at $\bfx$. We shall denote the set of edges by $\edge_\fs$.

\bdefn 
A \emph{unit assignment on $\bfG_\fs$} is a map $\cA:\edge_\fs \to \Ct$ such that the following hold.
\begin{itemize}
    \item[(Sq-G)] If $e_j^{\epsilon_j}$ for $j\in\{1,2,3,4\}$ form a directed loop that bounds a square, then \[\prod^4_{j=1} \cA(e_i)^{\epsilon_i}=-1.\]
    \item[(Hex-G)] If $e_j^{\epsilon_j}$ for $j\in\{1,2,3,4,5,6\}$ form a directed loop that bounds a hexagon, then \[\prod^6_{j=1} \cA(e_i)^{\epsilon_i}=1.\]
\end{itemize}
\edefn

\blem \label{Uniqueness of unit assignment on G}
If $\cA$ and $\cA^\p$ are two unit assignments on $\bfG_\fs$. Then there exists a map \[f:\bfS_\fs\to \Ct\]
 so that if $e$ is an edge from $\bfx$ to $\bfy$, then 
 \[f(\bfy)\cA(e)=\cA^\p(e)f(\bfx).\]
\elem

\bpf
We will mimic the construction in \cite[Proposition 4.7]{MOST2007grid}; see also \cite[Lemma 11.18]{BLSY}.

We construct a 2-dimensional CW-complex $\bfW_\fs$ with $\bfG_\fs$ as its $1$-skeleton as follows. We attach a $2$-cell along each loop with vertices whose $\fS_n$ coordinates are of the form 
\[\{\sigma,\sigma\tau_i,\sigma\tau_i\tau_j,\sigma\tau_j \}\text{ for some }| i-j| >1\]or of the form \[\{\sigma, \sigma\tau_i, \sigma\tau_i\tau_{i+1},\sigma\tau_i\tau_{i+1}\tau_i,\sigma\tau_{i+1}\tau_i,\sigma\tau_{i+1}\}\text{ for some }i.\] Note that these two kinds of relations together with $\tau_i^2=1$ form a complete set of relations of $\fS_n$ when we use $\{\tau_i\}_{i=1}^{n-1}$ as a generating set. Then $\bfW_\fs$ is simply connected since any loop in $\bfG_\fs$ must take one of the two forms listed above. 

Define a co-chain $T\in C^1(\bfW_\fs;\Ct)$ by \[T(e)=\cA^\p(e)\cA(e)^{-1}.\] The rules (Hex-G) and (Sq-G) imply that $T$ is a co-cycle, thus a co-boundary by simply-connectedness. Take $f:\bfS_\fs\to \Ct$ so that \[\delta f=T,\] this is the function that we are aiming for.
\epf

\bpf[Proof of the uniqueness in Proposition \ref{prop: unit extension lemma}]
This proof is essentially the same as in \cite[Theorem 4.2]{MOST2007grid} or \cite[Theorem 11.3]{BLSY}, only the notations change, but we include details to make our proof self-contained. We only focus on the unit assignment case, while the sign assignment case is obtained verbatim by replacing all $\Ct$ by $\{\pm 1\}$.

We first observe that by the properties we listed in Step II, any unit assignment $\wtU:\eRect_\fs\to \Ct$ gives rise to a unit assignment on $\bfG_\fs$ by restricting to the domain to thin rectangles. 

Now, we take two unit assignments, say $\wtU$ and $\wtU^\p$. By restricting the domains, we obtain two unit assignments $\cA$ and $\cA^\p$ on $\bfG_\fs$. By Lemma \ref{Uniqueness of unit assignment on G}, we have a map $f:\bfS_\fs\to \Ct$ relating $\cA$ and $\cA^\p$. We construct a map \[\cB:\eRect_\fs \to \Ct,~ \cB(r)=f(\bfy)\wtU(r)(\wtU^\p(r) f(\bfx))^{-1},\]
 for $r\in \eRect_\fs(\bfx,\bfy)$. Then, by definition, the map $\cB$ satisfies \begin{itemize}
     \item $\cB(r)=1$ for any thin rectangle that represents composition with $\tau_i$ in the $\fS_n$ coordinate for some $i\in \{1,,\ldots,n-1\}$.
     \item $\cB$ satisfies a commutative version of (Sq) rule, i.e.\ for any four distinct rectangles $r_1,r_2.r_3,r_4\in \eRect_\fs$ such that \[r_1\ast r_2=r_3\ast r_4,\] we have 
\[\cB(r_1)\cB(r_2)=\cB(r_3)\cB(r_4).\] 
     \item $\cB(r_1)\cB(r_2)=1$ when $r_1\ast r_2$ is a vertical annulus.
     \item $\cB(r_1)\cB(r_2)=1$ when $r_1\ast r_2$ is a horizontal annulus.
 \end{itemize}

 As in the proof of \cite[Theorem 4.2]{MOST2007grid}, we claim that $\cB$ is identically one. To see this, we first verify for thin rectangles using the first three properties and then repeat the inductive argument in \S \ref{Step III and IV: extension and square rule} with the (Sq) rule replaced by the commutative version. Note that $\cB\equiv 1$ implies that $f$ is a gauge transformation between $\wtU$ and $\wtU^\p$. This finishes the proof of the uniqueness part.
\epf

\section{Identification of grid and knot Floer homology}\label{sec: Identification of grid and knot Floer homology}

In this section, we analyze the relationship between grid homology and knot Floer homology over $\Z$ for lens space links and prove Proposition \ref{prop: main identification}.

The proof follows from the same idea as mentioned in Remark \ref{rem: id two ways} for the $S^3$ case. We generalize results in \cite{Sarkar2011sign,Eftehkary2021sign} to lens space links with necessary modifications and provide two ways to show the isomorphisms in Proposition \ref{prop: main identification}. Indeed, we obtain byproduct results about all coherent orientation systems and sign assignments, that is, not just for the canonical ones.

\subsection{Sign assignment}\label{subsec: Sign assignment-subsection}
In this subsection, we study modifications of sign assignments defined as in Definition \ref{defn: unit assignment}. 

We fix as in \S \ref{sec: Unit extension lemma-section}, a grid diagram $\bG$ of grid number $n$ for a link in lens space $L(p,q)$ and a spin$^c$ structure $\fs$ on $L(p,q)$. Similarly, let $\bfS_\fs$ be the set of generators belonging to $\fs$ and let $\eRect_\fs$ be the set of empty rectangles connecting generators in $\bfS_\fs$. Instead of the sign assignment from Definition \ref{defn: unit assignment} (denoted by $\cS:\eRect\to \{\pm 1\}$), we consider the following modifications of the sign assignment for the fixed spin$^c$ structure $\fs$.

\bdefn[{\cite{MOST2007grid,Sarkar2011sign,Eftehkary2021sign}}]\label{Sign assignmemt-def}
For a fixed spin$^c$ structure $\fs$ and a grid diagram $\bG$ of a lens space link, an \emph{$\fs$-sign assignment} is a map \[s:\eRect_\fs\to \{\pm1\}\] such that the following (Sq-sign) rule holds.

\begin{itemize}
    \item[(Sq-sign)] For any four distinct rectangles $r_1,r_2.r_3,r_4\in \eRect $ such that \[r_1\ast r_2=r_3\ast r_4,\] we have 
\[s(r_1)s(r_2)=-s(r_3)s(r_4).\] 
\end{itemize}
Two $\fs$-sign assignments $s_1$ and $s_2$ are gauge equivalent if there is a map $f:\bfS_\fs \to \{\pm1\}$ such that for any $r\in \eRect(\bfx,\bfy)$, we have \[f(\bfx)s_1(r)=s_2(r)f(\bfy).\]

Moreover, a \emph{true $\fs$-sign assignment} is a map $s:\eRect_\fs\to \{\pm1\}$ that satisfies the (Sq-sign) rule and the following two rules.
\begin{itemize}
    \item[(Ver-t)] If $r_1,r_2\in \eRect_\fs$ are two rectangles such that $r_1\ast r_2$ is a vertical annulus, then \[s(r_1)s(r_2)=-1.\] 
    \item[(Hor-t)] If $r_3,r_4\in \eRect_\fs$ are two rectangles such that $r_1\ast r_2$ is a horizontal annulus, then \[s(r_1)s(r_2)=1.\] 
\end{itemize}
 
A \emph{false $\fs$-sign assignment} is a map $s:\eRect_\fs\to \{\pm1\}$ that satisfies the (Sq-sign) rule and the following two rules.

\begin{itemize}
    \item[(Ver-f)] If $r_1,r_2\in \eRect_\fs$ are two rectangles such that $r_1\ast r_2$ is a vertical annulus, then \[s(r_1)s(r_2)=+1.\]
    \item[(Hor-f)] If $r_3,r_4\in \eRect_\fs$ are two rectangles such that $r_1\ast r_2$ is a horizontal annulus, then \[s(r_1)s(r_2)=-1.\]
\end{itemize}
\edefn
\brem\label{rem: existence fs sign}
Note that a true $\fs$-sign assignment can be obtained by restriction of a sign assignment. From Remark \ref{rem: our sign assignment} and Proposition \ref{prop: unit extension lemma}, we know the true $\fs$-sign assignment exists and is unique up to gauge equivalence. The false $\fs$-sign assignment is related to the holomorphic Heegaard Floer theory as in \cite{Eftehkary2021sign}.
\erem
Arguing as in Lemma \ref{Horizontal value independent of generator}, one can see the following lemma.
\blem\label{lem: independent of annulus}
Suppose that $s:\eRect_\fs\to\{\pm1\}$ is an $\fs$-sign assignment. Then, for any two rectangles $r_1$ and $r_2$ with height (resp. width) one so that $r_1\ast r_2$ is a horizontal (resp. vertical) annulus, the product $s(r_1)s(r_2)$ depends only on the position of the annulus, i.e.\ it is independent of the $\bfx$ for which we regard $r_1\ast r_2$ as an element in $\pi_2(\bfx,\bfx)$. 
\elem

Using Lemma \ref{lem: independent of annulus}, we see that there is a well-defined function \[\mathrm{Bd}_\fs: \{\fs\text{-sign assignments}\}/\text{gauge equivalence} \to \{\pm1\}^{2n}\] defined by sending $s$ to its values on the $n$ horizontal and $n$ vertical thin annuli. We shall denote the annuli by $H_1,\ldots,H_n$ and $V_1,\ldots,V_n$ and abuse the notation $s(V_i)$ and $s(H_i)$ to record the boundary values.

Inspired by results in \cite[\S 3]{Sarkar2011sign} for the $S^3$ case, we study the properties of $\mathrm{Bd}_\fs$ in the following lemmas.


\blem[{\cite[Theorem 3.5]{Sarkar2011sign}}]\label{Existence of 2^2N-1 sign assignments}
If $\ga=(h_1,\ldots,h_n,v_1,\ldots,v_n)\in \{\pm 1\}^{2n}$ satisfies 
\begin{equation} \label{Technical assumption on sign assignments}
    \prod_{i=1}^n h_i\cdot \prod_{i=1}^n v_i=(-1)^n,
\end{equation} then there exists an $\fs$-sign assignment $s$ on $\bG$ with $\mathrm{Bd}_\fs(s)=\ga$.
\elem
\bpf
Following \cite[Theorem 3.5]{Sarkar2011sign}, we do induction on the number\[N_{\ga}=\frac{1}{2}(| \{1\le i\le n|h_i=-1\} |+| \{1\le i\le n|v_i=1\}|).\] The proof is essentially the same as in the reference, but since we will further apply this construction later, we describe it in details. When $N_{\ga}=0$, what we desire is just a true $\fs$-assignment. The existence is guaranteed by Remark \ref{rem: existence fs sign}. 

For the inductive step, we do as in \cite[Theorem 3.5]{Sarkar2011sign}. We modify a given $\fs$-sign assignment by a co-chain in $C^2(\bG;\{\pm 1\})$. The most important observation here is that for any cochain $m \in C^2(\bG;\{\pm 1\})$ and $\fs$-sign assignment $s$ on $\bG$, the function on $\eRect_\fs$ defined by \[s^\p(r)=m(r)s(r)\] is another $\fs$-sign assignment. 

Suppose now the result has been proved for $\ga$ with $N_{\ga}<N$, for some $N>0$. Take any $\ga$ with $N_{\ga}=N$ and consider any $\ga^\p=(h^\p_1,\ldots,h^\p_n,v^\p_1,\ldots,v^\p_n)$, so that $N_{\ga^\p}=N-2$ and
\[| \{1\le i\le n|h_i\ne h^\p_i\}|+| \{1\le i\le n|v_i\ne v^\p_i\}|=2.\] By the induction hypothesis, there is an $\fs$-sign assignment $s_{\ga^\p}$ with $\mathrm{Bd}_\fs(s_{\ga^\p})=\ga^\p$. If \[| \{1\le i\le n|h_i\ne h^\p_i\}|=| \{1\le i\le n|v_i\ne v^\p_i\}|=1,\] suppose that $h_i\ne h_i^\p$ and $v_j\ne v_j^\p$. Choose a co-chain $m$ assigns $-1$ to one of the $p$ cells shared by $H_i$ and $V_j$ and $1$ to all other cells. Then, $s_{\ga}(r)=m(r)s_{\ga^\p}(r)$ is the desired $\fs$-sign assignment with $\mathrm{Bd}_\fs(s_{\ga})=\ga$. If \[| \{1\le i\le n|h_i\ne h^\p_i\}|=2,\] say $h_i\ne h_i^\p$ and $h_j\ne h_j^\p$, choose one cell among the $p$ cells in $H_i\cap V_1$ and one cell among the $p$-cells in $H_j\cap V_1$. Define a co-chain $m$ that assigns $-1$ to these two cells and $1$ to all others. Again, $s_{\ga}(r)=m(r)s_{\ga^\p}(r)$ is the desired $\fs$-sign assignment with $\mathrm{Bd}_\fs(s_{\ga})=\ga$. The case \[| \{1\le i\le n|v_i\ne v^\p_i\}|=2\] can be treated similarly. Now we finish the inductive step and conclude our proof.
\epf

\blem\label{lem: bd lemma} Suppose $s_1$ and $s_2$ are two $\fs$-sign assignments such that \[\mathrm{Bd}_\fs(s_1)=\mathrm{Bd}_\fs(s_2)\]and \eqref{Technical assumption on sign assignments} holds, i.e.\ \[\prod_{i=1}^n s_j(H_i)\cdot \prod_{i=1}^n s_j(V_i)=(-1)^n,\] for $j=1,2$, then $s_1$ and $s_2$ are gauge equivalent.
\elem
\brem\label{rem: technical reason}
 Due to some technical reason, we add the second assumption in our theorem, which makes it a little bit weaker than \cite[Theorem 3.6]{Sarkar2011sign}. Nevertheless, we will see below, this is enough for a correspondence between $\fs$-orientation systems and $\fs$-sign assignments, which we shall make precise in Theorem \ref{Correspondence between orientation systems and sign assignments}.
\erem
\bpf[Proof of Lemma \ref{lem: bd lemma}]
It follows from definition that gauge equivalence is an equivalence relation on the set of $\fs$-sign assignments, so it is enough to show that for any $\ga\in \{\pm1\}^{2n}$ satisfying the assumption above, there is an $\fs$-sign assignment $s$ so that if $\mathrm{Bd}_\fs(s^\p)=\ga$, then $s^\p$ is equivalent to $s$.

Using Lemma \ref{Existence of 2^2N-1 sign assignments}, we may choose $s$ to be of the form $s_0(r)m(r)$ for some true $\fs$-sign assignment $s_0$ and a $2$-cochain $m$. If $s^\p$ is another $\fs$-sign assignment with $\mathrm{Bd}_\fs(s^\p)=\ga$, then $s_0^\p$ defined by $s_0^\p(r)=m(r)s^\p(r)$ is a true $\fs$-sign assignment. 

By the existing uniqueness result, we know that $s_0$ and $s_0^\p$ are gauge equivalent, i.e.\ there exist a map $f: \bfS_\fs \to \{\pm 1\}$ such that for any $\bfx,\bfy\in \bfS_\fs$, and any $r\in \eRect_\fs(\bfx,\bfy)$, we have $s_0(r)=s_0^\p(r) f(\bfx)f(\bfy)$. This quickly leads to \[s(r)=s^\p(r) f(\bfx)f(\bfy),\] for any triple $(\bfx,\bfy,r)$ as above. This shows that $s$ and $s^\p$ are gauge equivalent, which is just what we need.
\epf

From Lemmas \ref{Existence of 2^2N-1 sign assignments} and \ref{lem: bd lemma}, we have the following corollaries.
\bcor\label{cor: false unique}
False $\fs$-sign assignment exists and is unique up to gauge equivalence.
\ecor

Although true and false $\fs$-sign assignments are not gauge equivalent, we show that they induce the isomorphic grid chain complex.
\bprop\label{True=False on grid chain complex}
True and false $\fs$-sign assignments determine isomorphic grid chain complexes for the minus, hat, and tilde versions.
\eprop
\bpf
From Remark \ref{rem: our sign assignment} and Corollary \ref{cor: false unique}, we have seen that both kinds of $\fs$-sign assignments exist and are unique up to gauge equivalence. From the discussion after \cite[Proposition 3.10]{Celoria_2023}, we know that gauge equivalent $\fs$-sign assignments lead to isomorphic chain complexes. In particular, the homology group depends only on the gauge equivalent class of the assignment but is independent of the specific $\fs$-sign assignment chosen. Therefore, it suffices to show that certain representatives of chain complexes computing these two kinds of homology theories can be identified directly.
		
We denote the horizontal annuli and vertical aunnli by $H_1,\ldots, H_n$ and $V_1,\ldots, V_n$, respectively. Using the construction of \cite[Theorem 3.5]{Sarkar2011sign} (See the proof of Lemma \ref{Existence of 2^2N-1 sign assignments} for details), we can construct a false $\fs$-sign assignment from a true one as follows.
		
Fix any true $\fs$-sign assignment $s_0$. Consider a cochain $m:C_2(\bfG)\to \{\pm 1\}$ that is defined on cells by \[m(c)=\begin{cases}
			-1&\text{there is an $X$-mark in this cell;} \\
			1&\text{otherwise};
		\end{cases}\]extended linearly. It follows directly that the function $s$ defined by $s(r)=s_0(r)m(r)$ is a false $\fs$-sign assignment. However, on each rectangle $r$ that we count in the minus, hat, and tilde versions of grid homology, we have $s_0(r)=s(r)$, since we block all those $X$-marks. Thus, we can conclude that $s$ and $s_0$ lead to canonically isomorphic chain complex.
	\epf
\subsection{Coherent orientation system}\label{subsec: Coherent orientation system}
In this subsection, we review the sign conventions in the holomorphic Heegaard Floer theory and the relationship to the combinatorial versions. 

Fix a Heegaard diagram $\cH=(\Sigma,\alpha,\beta,\bfz)$ of a  $3$-manifold $Y$ or $\cH=(\Sigma,\alpha,\beta,\bfz,\bfw)$  of a pair $(Y,L)$ consisting of a $3$-manifold and an oriented link inside it. Also fix a spin$^c$ structure $\fs$ on $Y$. As in \S \ref{sec: Unit extension lemma-section}, we use $\bfS_\fs$ to denote the set of all Heegaard Floer generators belong to $\fs$.

\bdefn(\cite[Definition 3.6]{ozsvath2004holomorphic})
An \emph{$\fs$-coherent orientation system} $\fo$ is a choice of non-vanishing section $\fo(\cD)$ of the determinant line bundle over each domain $\cD\in \pi_2(\bfx,\bfy)$ for all pairs $\bfx,\bfy\in \bfS_\fs$ such that it satisfies the \emph{gluing law} in the following sense.
\begin{itemize}
    \item We have $\fo(\cD_1)\wedge\fo(\cD_2)=\fo(\cD_1\ast \cD_2)$ under the identification coming from splicing.
    \item We have $\fo(u\ast S)=\fo(u)$ under the identification coming from the canonical orientation for the moduli space of holomorphic spheres.
\end{itemize}
\edefn

It was shown in \cite[\S 3]{ozsvath2004holomorphic} that determinant line bundles over the domains $\cD$ are trivial, so such a $\fs$-coherent orientation system always exists. In \cite[\S 5]{AE15}, the existence of such a $\fs$-coherent orientation system with certain good boundary degeneration was also demonstrated. For details on gluing of moduli spaces and splicing of holomorphic maps, we refer the readers to \cite{ozsvath2004holomorphic}. In our case, ``$\ast$'' simply means juxtaposition of rectangles. We will only focus on the $\fs$-orientation system for multi-based link Heegaard diagrams of genus $1$. To be concise, we will sometimes abbreviate $\fs$-coherent orientation system as $\fs$-orientation system. 

To determine an $\fs$-orientation system, we only need to make choices over the following domains.
\begin{enumerate}
    \item Fix a base generator $\bfx\in \bfS_\fs$ and choose a domain $\cD_{\bfy}\in \pi_2(\bfx,\bfy)$.
    \item A basis $\{P_1,\ldots,P_m\}$ for the set $\cP_{\cH,\fs}$ of periodic domains.
\end{enumerate}

To see why they are enough, note that any other domain $\cD\in \pi_2(\bfy,\bfz)$ can be written as $\sum_{i=1}^m a_i P_i+\cD_{\bfz}-\cD_{\bfy}$ for some coefficients $a_i\in\Z$. Hence $\fo(\cD)$ is uniquely determined by the compatibility of gluing and the choices we made above.

Following \cite[\S 2]{Sarkar2011sign}, we introduce the notions of strong and weak equivalence between $\fs$-coherent orientation systems. 
\bdefn
Two $\fs$-coherent orientation systems are called\begin{itemize}
    \item \emph{strongly equivalent} if they agree on all periodic domains;
    \item \emph{weakly equivalent} if they agree on all periodic domains without any basepoint.
\end{itemize}
\edefn

It follows from the analysis in \cite[\S 2]{Sarkar2011sign} that the set $\cP^0_{\cH,\fs}$ of periodic domains without any basepoint is a free abelian group of rank $b_1(Y)+l-1$, where $l=|L|$ is the number of components of $L$.

Let $\cO_{\cH,\fs}$ be the set of weak equivalence classes of $\fs$-orientation systems on a fixed Heegaard diagram $\cH$. We know that $\cO_{\cH,\fs}$ is a torseur over $\mathrm{Hom}(\cP_{\cH,\fs}^0,\Z/2)$. Therefore, we have exactly $2^{b_1(Y)+l-1}$ weak equivalence classes of $\fs$-orientation systems for a fixed spin$^c$ structure $\fs$.

Based on the fact that ``holomorphic disks=rectangles'' on a grid diagram, we know that an $\fs$-coherent orientation system $\fo$ on a grid diagram $\bG$ naturally induces an $\fs$-sign assignment $s_{\fo}$ on it. We describe more details in the following remark.

\brem
It was observed in \cite[\S 3.6]{ozsvath2004holomorphicknot} that on a general Heegaard diagram $\cH=(\Sigma,\alpha,\beta,\bfz)$, once we fix orientations on each $\alpha_i$ and $\beta_j$ and an ordering of $\alpha$ and $\beta$ curves, we have a complex trivialization of $T \Sym^{n} (\Sigma)$ restricting to the real tori $\TA$ and $\TB$. Here they used the fact that $T \TA\otimes_{\R} \C\cong T \Sym^{n} (\Sigma)|_{\TA}$ and $T \TB \otimes_{\R} \C\cong T \Sym^{n} (\Sigma)|_{\TB}$. In particular, for each $\bfx\in \TA\cap\TB$, we know that $T_{\bfx} \Sym^{n} (\Sigma)$ has a chosen trivialization (Choose to inherit an orientation from $\TA$ or $\TB$ once for all). For any $\cD\in\pi_2(\bfx,\bfy)$, a section of the determinant line bundle over $\cM(\cD)$ gives rise to an isomorphism $\epsilon: T_{\bfx} \Sym^{n} (\Sigma)\cong T_{\bfy} \Sym^{n} (\Sigma)$ when regarding $\cD$ as a flow line from $\bfx$ to $\bfy$. The sign $s(\cD)$ is determined by whether $\epsilon$ preserves or reverses the chosen orientation.
\erem
Denote the moduli space of a domain $\varphi\in \pi_2(\bfx,\bfy)$ by $\cM(\varphi)$ and let $\what{\cM}(\varphi)$ be its quotient by the $\R$ translation. Similarly, denote the moduli space of boundary degenerations $\phi \in \pi_2^{\alpha}(\bfx)$ and $\psi\in \pi_2^{\beta}(\bfx)$ by $\cN(\phi)$ and $\cN(\psi)$, respectively, and also use $\what{\cN}(\phi)$ and $\what{\cN}(\psi)$ to denote the quotient space of the $\R$-action. We have the following result.

\blem[{\cite[Lemma 5.4]{AE15}}]\label{lem: sign chosen}
Fix any $\fs$-orientation system $\fo$. Then all the moduli spaces of the form $\what{\cM}(\varphi)$, $\what{\cN}(\phi)$, $\what{\cN}(\psi)$ are oriented. Let $\phi \in \pi_2^{\alpha}(\bfx)$ and $\psi\in \pi_2^{\beta}(\bfx)$ be classes of $\alpha$ and $\beta$ boundary degeneration, respectively. Further suppose that the Maslov index $\mu(\phi)=\mu(\psi)=2$ and that $\what{\cN}(\phi)$ and $\what{\cN}(\psi)$ are smooth manifolds. Then, when they appear as boundaries of moduli spaces $\what{\cM}(\phi)$ and $\what{\cM}(\psi)$, the orientation on $\what{\cN}(\phi)$ agrees with the orientation as $\partial\what{\cM}(\phi)$, while the orientation on $\what{\cN}(\psi)$ is opposite to the orientation as $\partial\what{\cM}(\psi)$.
\elem

The result in Lemma \ref{lem: sign chosen} implies that the $\fs$-coherent orientation system on a grid diagram can be chosen so that the signed counts in $\what{\cN}(H_i)$ and $\what{\cN}(V_i)$ are either all $+1$ or all $-1$. Such an $\fs$-orientation system is said to have \emph{positive boundary degeneration} if all these counts are $+1$ and is said to have \emph{negative boundary degeneration} if all these counts are $-1$. Based on that, we generalize \cite[Theorem 1.1]{Eftehkary2021sign} to lens space links as follows.

\bprop[{\cite[Theorem 1.1 and Remark 2.1]{Eftehkary2021sign}}]\label{Negative=true,positive=false}
If $\fo$ is an $\fs$-coherent orientation system with negative (resp. positive) boundary degeneration in a grid diagram $\bG$ for a link in $L(p,q)$, then $s_{\fo}$ is a true (resp. false) $\fs$-sign assignment on $\bG$. Moreover, the knot Floer chain complex determined by $\fo$ is naturally identified with the grid chain complex determined by $s_{\fo}$.
\eprop
\bpf
The proof of \cite[Theorem 1.1]{Eftehkary2021sign} applies verbatim to this case since we only change the ambient manifold from $S^3$ to $L(p,q)$ and those analysis quoted from \cite[\S 5]{AE15} holds on any Heegaard diagram. 
\epf

\subsection{Weak equivalence classes}\label{subsec: Correspondence}
Fix a $l$-component link $L$ in $L(p,q)$, a grid diagram $\bG$ for $L$, a spin$^c$ structure $\fs$ and an $\fs$-sign assignment $s$ for the pair $(\bG,\fs)$ satisfying \eqref{Technical assumption on sign assignments}. For each component $L_i\subset L$, define \[V(L_i)=\{j\mid \text{ the } X \text{-mark in $V_j$ is in } L_i\}\] \[\aand H(L_i)=\{j\mid \text{ the } X \text{-mark in  $H_j$ is in } L_i\}.\] Let \
\[r_s(L_i)=\prod_{j\in H(L_j)} s(H_j) \cdot \prod_{j\in V(L_j)} s(V_j),\] be the sign of the link component $L_i$. 
\bdefn\label{defn: weak equ}
Two $\fs$-sign assignments $s_1$ and $s_2$ are \emph{weakly equivalent} if $r_{s_1}$ and $r_{s_2}$ are the same as functions $\{L_1,\ldots,L_l\}\to \{\pm1\}$. 
\edefn
It is clear that gauge equivalence between two assignments implies the weak equivalence between them. Let $\sS_\fs$ denote the set of weak equivalence class of $\fs$-sign assignments satisfying \eqref{Technical assumption on sign assignments}. Note that the extra assumption of \eqref{Technical assumption on sign assignments} is due to Remark \ref{rem: technical reason}. Then $\sS_\fs$ is clearly a set of size $2^{l-1}$.
The main purpose of this subsection is to prove the following propositions.
\bprop[{\cite[Theorem 3.8]{Sarkar2011sign}}]\label{prop: weak equivalent}
If two $\fs$-sign assignments $s_1$ and $s_2$ are weakly equivalent, then there
exists an $\fs$-sign assignment $s_2^\p$, which is gauge equivalent to $s_2$, such that $s_1$ and $s_2^\p$ agree on all the rectangles that avoid the $X$-marks and the $O$-marks.
\eprop
\bpf
The proof of \cite[Theorem 3.8]{Sarkar2011sign} applies verbatim, except that we should replace \cite[Theorem 3.6]{Sarkar2011sign} by Lemma \ref{lem: bd lemma}.
\epf

\bprop[{\cite[Theorem 3.9]{Sarkar2011sign}}]\label{Correspondence between orientation systems and sign assignments}
The map \[\Phi:\fo\mapsto s_{\fo}\] induces a bijection between the $\cO_{\bG,\fs}$ of $\fs$-orientation systems and $\sS_\fs$.
\eprop
\bpf
We first verify that for any grid diagram $\bG$ and any $\fs$-orientation system $\fo$ on $\bG$, the corresponding $\fs$-sign assignment $s_{\fo}$ satisfies \eqref{Technical assumption on sign assignments}. 



Note that on a grid diagram, horizontal annuli and vertical annuli play the roles of $\phi$ and $\psi$ in Lemma \ref{lem: sign chosen}, respectively. Then we have \[H_1\ast \cdots \ast H_n= V_1\ast \cdots \ast V_n,\]
so by the gluing law in Definition \ref{subsec: Coherent orientation system}, we must have \[\prod_{i=1}^n s_{\fo}(V_i) \cdot (-1)^n= \prod_{i=1}^n s_{\fo}(H_i),\]which verifies \eqref{Technical assumption on sign assignments}.

Since both $\cO_{\bG,\fs}$ and $\sS_\fs$ both consist of $2^{l-1}$ elements, to show the bijection, it suffices to show $\Phi$ is well-defined and injective.

In case of a grid diagram, $\cP_{\bG,\fs}^0$ has an explicit set of generators \[\{P_i=\sum_{j\in H(L_i)} H_j-\sum_{j\in V(L_i)} V_j\}_{i\in [1,l]},\] that subject to a single relation \[\sum_{i=1}^l P_i=0.\]Hence $\{P_i\}_{i\in[1,l-1]}$ form a basis of $\cP_{\bG,\fs}^0$. 

When $\fo_1$ and $\fo_2$ are weakly equivalent, they agree on each $P_i$. Let $s_k$ denote the $\fs$-sign assignment induced by $\fo_k$, for $k=1,2$. It follows from the definition of weak equivalence among $\fs$-orientation systems that $r_{s_1}$ agrees with $r_{s_2}$. This shows that $\Phi$ is well-defined and injective, so we conclude the proof of the desired bijection.
\epf

\subsection{Identification}
In this subsection, we prove the isomorphisms between grid and knot Floer homology.
\bpf[Proof of Theorem \ref{prop: main identification}]
 
 The arguments about gradings are mentioned in Remark \ref{rem: gradings}. So we only consider the arguments about $\Z$-coefficients.
 
 Previous work (e.g.\ \cite{Dowlin2024}) referred to the $\fs$-coherent orientation system with positive degeneration used in \cite[\S 5]{AE15} as the canonical choice for defining knot Floer homology over $\Z$, and referred to true $\fs$-sign assignments (e.g.\ \cite[\S 4.1]{MOST2007grid}) as the canonical choice for grid homology over $\Z$.
 
Similar to Remark \ref{rem: id two ways}, we provide two approaches to prove the proposition. 

The first approaches only apply to knots and the tilde and hat versions. We use the fact that there is only one weak equivalence class of $\fs$-sign assignments in the sense of Definition \ref{defn: weak equ}. Then the isomorphisms follow from Proposition \ref{prop: weak equivalent} and \eqref{eq: wti and what}.

The second approach applies to all cases, which is just a combination of Propositions \ref{True=False on grid chain complex} and \ref{Negative=true,positive=false}.
 \epf

\bibliographystyle{alpha}
\bibliography{ref.bib}

\end{document}

%% file: command.tex
\usepackage{pgfplots}
\pgfplotsset{compat=1.18}
\usepackage{amsmath, amssymb, amscd, mathrsfs, url, pinlabel,setspace,hyperref,verbatim,stmaryrd}
\usepackage[margin=1.25in,marginparwidth=1in,centering,letterpaper,dvips]{geometry}
\usepackage{color,dcpic,latexsym,graphicx,epstopdf,comment}
\usepackage[all]{xy}
\usepackage{tikz,pgfplots}
\usepackage{tikz-cd,circuitikz}
\usepackage{enumitem,upquote,tabularx,textcomp,setspace,color}
\usepackage{makecell}
\usepackage{caption} 
\xyoption{rotate}

\newtheorem*{rep@theorem}{\rep@title}
\newcommand{\newreptheorem}[2]{%
\newenvironment{rep#1}[1]{%
 \def\rep@title{#2 \ref{##1}}%
 \begin{rep@theorem}}%
 {\end{rep@theorem}}}
\makeatother

\newtheorem {theorem}{Theorem}
\newreptheorem{theorem}{Theorem}
\newtheorem {lemma}[theorem]{Lemma}
\newtheorem {proposition}[theorem]{Proposition}
\newtheorem {corollary}[theorem]{Corollary}

\numberwithin{equation}{section}
\numberwithin{theorem}{section}

\theoremstyle{definition}
\newtheorem{definition}[theorem]{Definition}
\newtheorem{construction}[theorem]{Construction}
\newtheorem{data}[theorem]{Data}
\newtheorem{notation}[theorem]{Notation}

\newtheorem{remark}[theorem]{Remark}

\newtheorem{example}[theorem]{Example}
\newtheorem*{ack}{Acknowledgement}
\newtheorem*{org}{Organization}

\newcommand{\Z}{\mathbb{Z}}
\newcommand{\N}{\mathbb{N}}
\newcommand{\R}{\mathbb{R}}
\newcommand{\C}{\mathbb{C}}
\newcommand{\F}{\mathbb{F}}

\newcommand{\Ct}{\mathbb{C}^\times}

\newcommand{\bG}{\mathbb{G}}

\newcommand{\bfS}{\mathbf{S}}
\newcommand{\bfG}{\mathbf{G}}

\newcommand{\bfW}{\mathbf{W}}

\newcommand{\cA}{\mathcal{A}}
\newcommand{\cB}{\mathcal{B}}

\newcommand{\cD}{\mathcal{D}}

\newcommand{\cH}{\mathcal{H}}

\newcommand{\cM}{\mathcal{M}}
\newcommand{\cN}{\mathcal{N}}
\newcommand{\cP}{\mathcal{P}}

\newcommand{\cR}{\mathcal{R}}
\newcommand{\cS}{\mathcal{S}}
\newcommand{\sS}{\mathscr{S}}

\newcommand{\cU}{\mathcal{U}}

\newcommand{\fS}{\mathfrak{S}}

\newcommand{\fs}{\mathfrak{s}}

\newcommand{\wti}[1]{{\widetilde{#1}}}
\newcommand{\what}[1]{{\widehat{#1}}}

\newcommand{\Sym}{\mathrm{Sym}}

\newcommand{\id}{\operatorname{id}}

\usepackage{extarrows}
\usepackage{mathabx}
\usepackage{amsbsy}
\usepackage{appendix}
\usepackage{float}
\usepackage{subfigure}
\usepackage[numbers,sort&compress]{natbib}
\usepackage{amsthm}
\usepackage{geometry}
\usepackage{fancyhdr}
\usepackage{overpic}
\usepackage{mathrsfs}
\usepackage{colonequals}
\usepackage{microtype}
\usepackage{diagbox}
\usepackage{tabularx}

\newcommand{\bpf}{\begin{proof}}
\newcommand{\epf}{\end{proof}}
\newcommand{\bthm}{\begin{theorem}}
\newcommand{\ethm}{\end{theorem}}
\newcommand{\bprop}{\begin{proposition}}
\newcommand{\eprop}{\end{proposition}}
\newcommand{\bcor}{\begin{corollary}}
\newcommand{\ecor}{\end{corollary}}
\newcommand{\blem}{\begin{lemma}}
\newcommand{\elem}{\end{lemma}}
\newcommand{\bdefn}{\begin{definition}}
\newcommand{\edefn}{\end{definition}}
\newcommand{\bcons}{\begin{construction}}
\newcommand{\econs}{\end{construction}}
\newcommand{\bdata}{\begin{data}}
\newcommand{\edata}{\end{data}}
\newcommand{\bexmp}{\begin{example}}
\newcommand{\eexmp}{\end{example}}
\newcommand{\brem}{\begin{remark}}
\newcommand{\erem}{\end{remark}}
\newcommand{\bnot}{\begin{notation}}
\newcommand{\enot}{\end{notation}}
\newcommand{\benu}{\begin{enumerate}}
\newcommand{\benum}{\begin{enumerate}[leftmargin=*]}
\newcommand{\eenu}{\end{enumerate}}
\newcommand{\beq}{\begin{equation}}
\newcommand{\eeq}{\end{equation}}

\newcommand{\al}{\alpha}
\newcommand{\be}{\beta}
\newcommand{\ga}{\gamma}

\newcommand{\ot}{\otimes}

\newcommand{\p}{\prime}

\newcommand{\bfx}{\mathbf{x}}

\newcommand{\bfy}{{\mathbf{y}}}
\newcommand{\bfz}{{\mathbf{z}}}
\newcommand{\bfw}{{\mathbf{w}}}

\newcommand{\aand}{\ \text{and}\ }

\newcommand{\ra}{\rightarrow}
\newcommand{\eRect}{\mathrm{Rect}^\circ}
\newcommand{\tRect}{\mathrm{tRect}}
\newcommand{\Rect}{\mathrm{Rect}}
\newcommand{\wtU}{\widetilde{\cU}}

\newcommand{\edge}{\mathbf{E}}
\newcommand{\fo}{\mathfrak{o}}
\newcommand{\cO}{\mathcal{O}}
\newcommand{\TA}{\mathbb{T}_\alpha}
\newcommand{\TB}{\mathbb{T}_\beta}


%% file: ref.bib
@article {BLSY,
	author = {Baldwin, John A. and Li, Zhenkun and Sivek, Steven and Ye,Fan},
	title={A spectral sequence from knot Floer homology to instanton knot homology}, 
      year={2026},
      journal={arXiv preprint arXiv:2612.26867},
      eprint={2612.26867},
      archivePrefix={arXiv},
      primaryClass={math.GT},
      url={https://arxiv.org/abs/2612.26867},}

@article {hexagon:2612.04421v2,
  title={On the spectral sequence from sutured Floer homology to sutured instanton homology},
  author={{Hui Jia}},
  key={hexagon:2612.04421v2},
  howpublished={Hexagon preprint hexagon:2612.04421v2},
  year={2026},
  note={Contributor credit: Hui Jia. Text origin: A mix of human-written and AI-generated. Some parts of this contribution, but not all, have been checked and understood by a human. Declared AI tools: OpenAI ChatGPT Astra 6.3},
  url={https://hexagonmath.org/2612.04421v2},
}

@article {Dowlin2024,
	AUTHOR = {Dowlin, Nathan},
	TITLE = {A spectral sequence from {K}hovanov homology to knot {F}loer
	homology},
	JOURNAL = {J. Amer. Math. Soc.},
	FJOURNAL = {Journal of the American Mathematical Society},
	VOLUME = {37},
	YEAR = {2024},
	NUMBER = {4},
	PAGES = {951--1010},
	ISSN = {0894-0347,1088-6834},
	MRCLASS = {57K18},
	MRNUMBER = {4777638},
	DOI = {10.1090/jams/1039},
	URL = {https://doi.org/10.1090/jams/1039},
}

@article{Celoria_2023, 
title={A note on grid homology in lens spaces: $\mathbb{Z}$ coefficients and computations}, 
volume={65}, DOI={10.1017/S0017089523000058}, 
number={2}, 
journal={Glasgow Mathematical Journal}, 
author={Celoria, Daniele}, 
year={2023}, 
pages={457–479}}

@misc{tripp2021gridhomologylensspace,
	title={On grid homology for lens space links: combinatorial invariance and integral coefficients}, 
	author={Samuel Tripp},
	year={2021},
	eprint={2110.00663},
	note={arXiv:2110.00663, v1}}

@article {BGH08,
	AUTHOR = {Baker, Kenneth L. and Grigsby, J. Elisenda and Hedden,
	Matthew},
	TITLE = {Grid diagrams for lens spaces and combinatorial knot {F}loer
	homology},
	JOURNAL = {Int. Math. Res. Not. IMRN},
	FJOURNAL = {International Mathematics Research Notices. IMRN},
    Volume= {2008},
	YEAR = {2008},
	NUMBER = {10},
	PAGES = {Art. ID rnm024, 39},
	ISSN = {1073-7928,1687-0247},
	MRCLASS = {57M27 (57R58)},
	MRNUMBER = {2429242},
	MRREVIEWER = {Sabin\ Cautis},
	DOI = {10.1093/imrn/rnn024},
	URL = {https://doi.org/10.1093/imrn/rnn024},
}

@article{kronheimer2010knots,
	author = {Kronheimer, Peter B. and Mrowka, Tomasz S.},
	fjournal = {Journal of Differential Geometry},
	issn = {0022-040X},
	journal = {J. Differ. Geom.},
	mrclass = {57R58 (57M25 57M27)},
	mrnumber = {2652464},
	mrreviewer = {Nikolai N. Saveliev},
	number = {2},
	pages = {301--364},
	title = {Knots, sutures, and excision},
	url = {http://projecteuclid.org/euclid.jdg/1274707316},
	volume = {84},
	year = {2010}}

@unpublished{Rasmussen2003,
	author = {Rasmussen, Jacob},
        note = {arXiv:math/0306378, v1},
	title = {{Floer homology and knot complements}},
	year = {2003}}

@article {MOST2007grid,
    AUTHOR = {Manolescu, Ciprian and Ozsv\'{a}th, Peter and Szab\'{o},
              Zolt\'{a}n and Thurston, Dylan},
     TITLE = {On combinatorial link {F}loer homology},
   JOURNAL = {Geom. Topol.},
  FJOURNAL = {Geometry \& Topology},
    VOLUME = {11},
      YEAR = {2007},
     PAGES = {2339--2412},
      ISSN = {1465-3060,1364-0380},
   MRCLASS = {57R58 (57M25 57M27)},
  MRNUMBER = {2372850},
MRREVIEWER = {Thomas\ E.\ Mark},
       DOI = {10.2140/gt.2007.11.2339},
       URL = {https://doi.org/10.2140/gt.2007.11.2339},
}

@article {MOS2009knot,
    AUTHOR = {Manolescu, Ciprian and Ozsv\'{a}th, Peter and Sarkar,
              Sucharit},
     TITLE = {A combinatorial description of knot {F}loer homology},
   JOURNAL = {Ann. of Math. (2)},
  FJOURNAL = {Annals of Mathematics. Second Series},
    VOLUME = {169},
      YEAR = {2009},
    NUMBER = {2},
     PAGES = {633--660},
      ISSN = {0003-486X,1939-8980},
   MRCLASS = {57R58 (57M27)},
  MRNUMBER = {2480614},
MRREVIEWER = {Burak\ Ozbagci},
       DOI = {10.4007/annals.2009.169.633},
       URL = {https://doi.org/10.4007/annals.2009.169.633},
}

@article {OSS2014sign,
    AUTHOR = {Ozsv\'{a}th, Peter and Stipsicz, Andr\'{a}s I. and Szab\'{o},
              Zolt\'{a}n},
     TITLE = {Combinatorial {H}eegaard {F}loer homology and sign
              assignments},
   JOURNAL = {Topology Appl.},
  FJOURNAL = {Topology and its Applications},
    VOLUME = {166},
      YEAR = {2014},
     PAGES = {32--65},
      ISSN = {0166-8641,1879-3207},
   MRCLASS = {57Rxx (57Mxx)},
  MRNUMBER = {3179787},
MRREVIEWER = {Burak\ Ozbagci},
       DOI = {10.1016/j.topol.2013.10.025},
       URL = {https://doi.org/10.1016/j.topol.2013.10.025},
}

@book {OSS2015grid,
    AUTHOR = {Ozsv\'{a}th, Peter S. and Stipsicz, Andr\'{a}s I. and
              Szab\'{o}, Zolt\'{a}n},
     TITLE = {Grid homology for knots and links},
    SERIES = {Mathematical Surveys and Monographs},
    VOLUME = {208},
 PUBLISHER = {American Mathematical Society, Providence, RI},
      YEAR = {2015},
     PAGES = {x+410},
      ISBN = {978-1-4704-1737-6},
   MRCLASS = {57M27 (53D10 57M25 57R17 57R58)},
  MRNUMBER = {3381987},
MRREVIEWER = {Paolo\ Ghiggini},
       DOI = {10.1090/surv/208},
       URL = {https://doi.org/10.1090/surv/208},
}

@article {Sarkar2011sign,
    AUTHOR = {Sarkar, Sucharit},
     TITLE = {A note on sign conventions in link {F}loer homology},
   JOURNAL = {Quantum Topol.},
  FJOURNAL = {Quantum Topology},
    VOLUME = {2},
      YEAR = {2011},
    NUMBER = {3},
     PAGES = {217--239},
      ISSN = {1663-487X,1664-073X},
   MRCLASS = {57M27 (57R58)},
  MRNUMBER = {2812456},
MRREVIEWER = {Adam\ M.\ Lowrance},
       DOI = {10.4171/QT/20},
       URL = {https://doi.org/10.4171/QT/20},
}

@article {Eftehkary2021sign,
    AUTHOR = {Eftekhary, Eaman},
     TITLE = {On sign assignments in link {F}loer homology},
   JOURNAL = {Michigan Math. J.},
  FJOURNAL = {Michigan Mathematical Journal},
    VOLUME = {70},
      YEAR = {2021},
    NUMBER = {1},
     PAGES = {207--212},
      ISSN = {0026-2285,1945-2365},
   MRCLASS = {57K18},
  MRNUMBER = {4255090},
MRREVIEWER = {Nikolai\ N.\ Saveliev},
       DOI = {10.1307/mmj/1592013614},
       URL = {https://doi.org/10.1307/mmj/1592013614},
}

@article {Gallais2008sign,
    AUTHOR = {Gallais, \'{E}tienne},
     TITLE = {Sign refinement for combinatorial link {F}loer homology},
   JOURNAL = {Algebr. Geom. Topol.},
  FJOURNAL = {Algebraic \& Geometric Topology},
    VOLUME = {8},
      YEAR = {2008},
    NUMBER = {3},
     PAGES = {1581--1592},
      ISSN = {1472-2747,1472-2739},
   MRCLASS = {57R58},
  MRNUMBER = {2443255},
       DOI = {10.2140/agt.2008.8.1581},
       URL = {https://doi.org/10.2140/agt.2008.8.1581},
}

@article{ozsvath2004holomorphic,
	Author = {Ozsv\'{a}th, Peter S. and Szab\'{o}, Zolt\'{a}n},
	Doi = {10.4007/annals.2004.159.1027},
	Fjournal = {Annals of Mathematics. Second Series},
	Issn = {0003-486X},
	Journal = {Ann. of Math. (2)},
	Mrclass = {57M27 (32Q65 57R58)},
	Mrnumber = {2113019},
	Mrreviewer = {Thomas E. Mark},
	Number = {3},
	Pages = {1027--1158},
	Title = {Holomorphic disks and topological invariants for closed three-manifolds},
	Url = {https://doi.org/10.4007/annals.2004.159.1027},
	Volume = {159},
	Year = {2004}}

@article{ozsvath2004holomorphicknot,
	author = {Ozsv\'{a}th, Peter S. and Szab\'{o}, Zolt\'{a}n},
	doi = {10.1016/j.aim.2003.05.001},
	fjournal = {Advances in Mathematics},
	issn = {0001-8708},
	journal = {Adv. Math.},
	mrclass = {57M27 (57R58)},
	mrnumber = {2065507},
	mrreviewer = {Stanislav Jabuka},
	number = {1},
	pages = {58--116},
	title = {Holomorphic disks and knot invariants},
	url = {https://doi.org/10.1016/j.aim.2003.05.001},
	volume = {186},
	year = {2004}}

@article{ozsvath2008multivariable,
	Author = {Ozsv\'{a}th, Peter S. and Szab\'{o}, Zolt\'{a}n},
	Doi = {10.2140/agt.2008.8.615},
	Fjournal = {Algebraic \& Geometric Topology},
	Issn = {1472-2747},
	Journal = {Algebr. Geom. Topol.},
	Mrclass = {57M27 (57M25 57R58)},
	Mrnumber = {2443092},
	Mrreviewer = {Stanislav Jabuka},
	Number = {2},
	Pages = {615--692},
	Title = {Holomorphic disks, link invariants and the multi-variable {A}lexander polynomial},
	Url = {https://doi.org/10.2140/agt.2008.8.615},
	Volume = {8},
	Year = {2008}}

@article{YH2025grid,
	author = {Xiao, Yonghan},
    journal={arXiv preprint arXiv:2501.03579},
	title = {{Grid homology for singular links in lens spaces and a resolution cube}},
        year = {2025}}

@article{TY2024infinity,
      title={Eigendecomposition for instantons via infinity-category}, 
      journal={arXiv preprint arXiv:2611.30364},
      author={Longke Tang and Fan Ye},
      year={2026},
      eprint={2611.30364},
      archivePrefix={arXiv},
      primaryClass={math.GT},
      url={https://arxiv.org/abs/2611.30364}, 
}

@article {AE15,
    AUTHOR = {Alishahi, Akram S. and Eftekhary, Eaman},
     TITLE = {A refinement of sutured {F}loer homology},
   JOURNAL = {J. Symplectic Geom.},
  FJOURNAL = {The Journal of Symplectic Geometry},
    VOLUME = {13},
      YEAR = {2015},
    NUMBER = {3},
     PAGES = {609--743},
      ISSN = {1527-5256,1540-2347},
   MRCLASS = {57R58 (57R15)},
  MRNUMBER = {3412088},
MRREVIEWER = {Paolo\ Ghiggini},
       DOI = {10.4310/JSG.2015.v13.n3.a3},
       URL = {https://doi.org/10.4310/JSG.2015.v13.n3.a3},
}

@article {BG2009grid,
    AUTHOR = {Baker, Kenneth L. and Grigsby, J. Elisenda},
     TITLE = {Grid diagrams and {L}egendrian lens space links},
   JOURNAL = {J. Symplectic Geom.},
  FJOURNAL = {The Journal of Symplectic Geometry},
    VOLUME = {7},
      YEAR = {2009},
    NUMBER = {4},
     PAGES = {415--448},
      ISSN = {1527-5256,1540-2347},
   MRCLASS = {57M25 (57R17)},
  MRNUMBER = {2552000},
MRREVIEWER = {Quach thi C\^am V\^an},
       DOI = {10.4310/jsg.2009.v7.n4.a2},
       URL = {https://doi.org/10.4310/jsg.2009.v7.n4.a2},
}

@unpublished{Rasmussen2007,
	author = {Rasmussen, Jacob},
        note = {arXiv:0710.2531, v1},
	title = {{Lens space surgeries and L-space homology spheres}},
	year = {2007}}

@article {Hedden2011simple,
    AUTHOR = {Hedden, Matthew},
     TITLE = {On {F}loer homology and the {B}erge conjecture on knots
              admitting lens space surgeries},
   JOURNAL = {Trans. Amer. Math. Soc.},
  FJOURNAL = {Transactions of the American Mathematical Society},
    VOLUME = {363},
      YEAR = {2011},
    NUMBER = {2},
     PAGES = {949--968},
      ISSN = {0002-9947,1088-6850},
   MRCLASS = {57M25 (57M27 57R58)},
  MRNUMBER = {2728591},
MRREVIEWER = {Adam\ M.\ Lowrance},
       DOI = {10.1090/S0002-9947-2010-05117-7},
       URL = {https://doi.org/10.1090/S0002-9947-2010-05117-7},
}
